\documentclass[12pt,reqno]{amsart}
\usepackage{latexsym}
\usepackage{amsmath,amssymb,amsfonts}
\usepackage{graphicx,color}
\usepackage{mathrsfs}
\usepackage[colorlinks]{hyperref}

\newtheorem{thm}{Theorem}[section]

\newtheorem{prop}[thm]{Proposition}
\newtheorem{lem}[thm]{Lemma}
\theoremstyle{definition}

\newtheorem{assum}{Assumption}

\theoremstyle{remark}
\newtheorem{rem}[thm]{Remark}
\newtheorem{example}[thm]{Example}

\newcommand{\R}{\mathbb{R}}
\newcommand{\Nt}{\mathbb{N}}
\newcommand{\jb}[1]{\langle #1\rangle}
\newcommand{\D}{\mathcal{D}}
\newcommand{\one}{\mathbf{1}}
\newcommand{\ep}{\varepsilon}
\DeclareMathOperator{\Dom}{Dom}

\numberwithin{equation}{section}

\title[Viscoelastic damped wave equations on measure spaces]{
	Nonlinear viscoelastic damped wave equations on metric measure spaces}

\author{Masahiro Ikeda}
\address{
Masahiro Ikeda \endgraf
Graduate School of Information Science and Technology \endgraf
The University of Osaka \endgraf
1-5, Yamadaoka, Suita-shi, Osaka
565-0871, Japan/\endgraf
Center for Advanced Intelligence Project \endgraf
RIKEN, Japan
}
\email{ikeda@ist.osaka-u.ac.jp/masahiro.ikeda@a.riken.jp}

\author{Vishvesh Kumar}
\address{Vishvesh Kumar \endgraf Department of Mathematical Sciences, Indian Institute of Technology (BHU),
Varanasi, Uttar Pradesh, 221005, India.}
\email{vishveshmishra@gmail.com / vishvesh.mat@iitbhu.ac.in}

\author{Shyam Swarup Mondal} \address{Shyam Swarup Mondal
	\endgraf Stat-Math unit,
	Indian Statistical Institute Kolkata,
	BT Road,  Baranagar, Kolkata 700108, India}
\email{mondalshyam055@gmail.com}


\begin{document}


\begin{abstract}
	Let $(X,\mu)$ be a $\sigma$-finite measure space, and let $A$ be a non-negative self-adjoint operator on $L^2(X)$ whose heat semigroup satisfies $\|e^{-tA}\|_{L^2\to L^\infty}\lesssim t^{-\beta}$ for some $\beta>0$. In this paper, we study the Cauchy problem for the semilinear wave equation with both frictional and viscoelastic damping terms
	\[
	\partial_t^2 u + Au + \partial_t u +\partial_t A u = F(u), \qquad |F(u)|\lesssim |u|^{p},
	\]
	where $p>1$. Using the spectral decomposition of $A$, first we derive $L^q-L^2$ decay estimates for the corresponding linear problem, $1\le q\le 2$.  
    We then prove the global existence of solutions for small initial data for the supercritical case $p\geq 1+\frac{q}{2\beta}$. The abstract framework covers, among others, the Laplacian on $\R^n$, the subLaplacian on the Heisenberg group, the Dirichlet Laplacian on open sets, Schr\"odinger operators with Kato-type or repulsive delta potentials, uniformly elliptic operators, the Laplacian on the Sierpinski gasket, and fractional powers of such operators.
\end{abstract}

\maketitle

\section{Introduction}
Let $(X,\mu)$ be a $\sigma$-finite measure space, and let $A$ be a non-negative self-adjoint operator on $L^2(X)$. We consider the Cauchy problem for the semilinear wave equation with frictional and viscoelastic damping
\begin{equation}\label{ndw}
	\begin{cases}
		\partial_t^2 u + Au + \partial_t u +\partial_t A u = F(u),
		\quad &(t,x) \in (0,T) \times X,\\
		u(0,x) = u_0(x),\quad \partial_t u(0,x) = u_1(x),\quad &x\in X,
	\end{cases}
\end{equation}
where $T>0$, $u_0$ and $u_1$ are prescribed real-valued initial data, and $F : \R \to \R$ satisfies $F(0)=0$ and
\begin{equation}\label{condi-F}
	|F(z_1) - F(z_2)| \le C (|z_1|+|z_2|)^{p-1}|z_1-z_2|
\end{equation}
for all $z_1,z_2 \in\R$ and some $p>1$. Typical examples are $F(u)=|u|^{p-1}u$ and $F(u) = \pm|u|^p$.

When $X=\R^n$ and $A=-\Delta$, equation \eqref{ndw} takes the form
\[
\partial_t^2 u -\Delta u + \partial_t u -\Delta \partial_t u = F(u).
\]
The presence of two damping terms has different effects on the solution. The frictional damping $\partial_t u$ gives rise to parabolic behaviour at large times, known as the diffusion phenomenon, whereas the viscoelastic damping $-\Delta\partial_t u$ provides a smoothing effect at high frequencies. Ikehata and Sawada \cite{IkeSaw-2016} derived the asymptotic profile of solutions to the corresponding linear problem and showed that the frictional damping determines the large-time behaviour. For the semilinear problem, D'Abbicco \cite{DAb-2017} obtained $L^1$--$L^1$ estimates and proved the global existence of small-data solutions in the supercritical regime. Ikehata and Takeda \cite{IkeTak-2017,IkeTak-2019} studied the critical exponent and the large-time behaviour of global solutions.

In \cite{IkeTak-2017}, they proved the global existence of small-data solutions for
\begin{equation}\label{IT-range}
	n=1,2,\ p>1+\tfrac2n;\qquad n=3,\ p\in[2,3];\qquad n=4,\ p=2,
\end{equation}
with initial data in $(L^1\cap H^{1})\times(L^1\cap L^2)$. If $\partial_t\nabla u$ is also estimated, the initial data are taken in $(L^1\cap H^1)\times(L^1\cap H^1)$. They further obtained the decay estimate of the form 
\[
\|\partial_t^\ell|\nabla|^ku(t)\|_{L^2}\lesssim(1+t)^{-\frac n4-\frac k2-\ell}
\]
and showed that the solution has the asymptotic profile $MG_t$, where $G_t$ is the Gauss kernel and $M:= \int_{\mathbb{R}^n} (u_0(x)+u_1(x)) dx$. Moreover, they further proved that in every spatial dimension \(n\), no global solution exists for $1<p\le 1+\frac2n$ whenever $\int u_0\,dx>0$ and $\int u_1\,dx>0$. Thus, for $n=1,2$, the critical exponent is the Fujita exponent $1+\frac{2}{n}$. This is also the critical exponent for the semilinear heat equation \cite{Fujita} and the semilinear damped wave equation $\partial_t^2u-\Delta u+\partial_t u = F(u)$; see \cite{Mat-1976,TodYor-2001,Zha-2001,IkeOht-2002,IkeTan-2005,HKN-2004,Nar-2004,Nis-2003,HO-2004,IIOW-2019} and the references therein.  

On the other hand, it is natural to study damped wave equations in more general settings, such as domains, manifolds, groups, fractals, and perturbations of the Laplacian by potentials. In particular, semilinear damped wave equations on the Heisenberg group and graded Lie groups were studied in \cite{DKMR2024,DKMR2026}, while nonlinear viscoelastic
damped wave equations on compact Lie groups were
investigated in \cite{BKM2024}. These settings can be treated within a unified framework by replacing the Fourier transform with the spectral decomposition associated with a self-adjoint operator. For abstract damped wave equations and the corresponding diffusion phenomenon, we refer to \cite{Ike-2002,IkeNis-2003,ChiHar-2003,RTY-2011,RTY-2016,TayTod-2020}, and for nonlinear problems on groups, to \cite{RT-2019,GP-2020,Pal-2020}.

Recently, the first author with Taniguchi and Wakasugi \cite{ITW-2021} developed a framework for the semilinear damped wave equation $\partial_t^2 u+Au+\partial_t u = F(u)$ on measure spaces, assuming only a decay estimate for the heat semigroup $e^{-tA}$. The purpose of the present paper is to extend their approach to the doubly damped problem \eqref{ndw}. Due to the presence of the viscoelastic damping term, the linear evolution operators possess a better structure than those arising in the purely frictional case, since the characteristic roots are explicitly given by $-1$ and $-\lambda$. As a consequence, the high-frequency part of the evolution operators is bounded on the energy space, and the entire analysis can be carried out for initial data in $H^1(A)\times L^2(X)$, with additional $L^q$-integrability, without imposing any further regularity assumptions.
\medskip

We use the spectral decomposition associated with $A$. For a Borel measurable function $\phi$ on $\R$, the operator $\phi(A)$ is defined by
\begin{align}\label{Spectral}
 \phi(A) = \int_{\sigma(A)} \phi(\lambda)\, dE_{A}(\lambda)   
\end{align}
with domain
\[
\Dom (\phi(A)) =
\left\{
f \in L^2(X) : \int_{\sigma(A)} |\phi(\lambda)|^2\, d\|E_A(\lambda) f\|_{L^2}^2 < \infty
\right\},
\]
where $\sigma(A)\subset[0,\infty)$ denotes the spectrum of $A$, and $\{E_{A}(\lambda)\}_{\lambda\in\R}$ is the spectral resolution of the identity associated with $A$. In particular, if $\phi$ is bounded, then $\phi(A)$ defines a bounded operator on $L^2(X)$ satisfying
\[
\|\phi(A)\|_{L^2\to L^2}
\le \sup_{\lambda\in\sigma(A)}|\phi(\lambda)|.
\]
We use the notation $\jb{t} := (1 + t^2)^{\frac12}$, while $\one_{I}=\one_{I}(\lambda)$ denotes the characteristic function of a set $I \subset \R$. For $1\le q\le\infty$, we denote by $L^q(X)$ the usual Lebesgue space with respect to $\mu$, equipped with the norm $\|\cdot\|_{L^q}$. For $s\in\R$ and $f\in L^2(X)$, with $f\in \Dom((I+A)^{s/2})$ when $s>0$, we set
\[
\|f\|_{H^s(A)} := \|(I+A)^{\frac{s}{2}} f\|_{L^2},
\qquad
H^s(A) := \{ f\in L^2(X) : \|f\|_{H^s(A)}<\infty\}
\quad (s\ge 0).
\]
If $s_1\le s_2$, then
\[
\|f\|_{H^{s_1}(A)}\le \|f\|_{H^{s_2}(A)}.
\]
In particular $ 
\|f\|_{H^{s}(A)}\le\|f\|_{L^2}$ 
for $s\le 0$. For normed spaces $V$ and $W$, we write $\|\cdot\|_{V \to W}$ for the operator norm from $V$ to $W$. For $1\le q\le 2$ and $\beta>0$, we define
\begin{equation}\label{def:gamma}
	\gamma_q := 2\beta\left(\frac1q-\frac12\right).
\end{equation}

\medskip

We impose the following assumptions on the operator $A$ and its associated semigroup.

\begin{assum}\label{assum:A}
	Let $A$ be a non-negative self-adjoint operator on $L^2(X)$. We assume that its semigroup $(e^{-tA})_{t\ge0}$ satisfies
	\begin{equation}\label{ass:A}
		\|e^{-tA}\|_{L^2\to L^\infty} \lesssim t^{-\beta},
		\quad t>0,
	\end{equation}
	for some $\beta>0$.
\end{assum}

\begin{assum}\label{assum:B}
	If $\beta>1/2$, we assume that
	\[
	\|e^{-tA}\|_{L^{q}\to L^{q}} \lesssim 1
	\quad \text{and}\quad
	\|e^{-tA}\|_{L^{q}\to L^{\infty}}
	\lesssim t^{-\frac{2\beta}{q}},
	\quad t>0,
	\]
	for every $q\in(\frac{4\beta}{4\beta-1},4\beta)$.
\end{assum}
In the particular case $X=\R^n$ and $A=-\Delta$, Assumption \ref{assum:A} is satisfied with $\beta=n/4$, while Assumption \ref{assum:B} holds for $n\ge3$. Further examples are presented in Section \ref{sec:examples}. Assumptions \ref{assum:A} and \ref{assum:B} correspond to Assumptions 2.1 and 2.5, respectively, in \cite{ITW-2021}. In the present paper, Assumption \ref{assum:B} is used only to establish the critical Sobolev inequality in Lemma \ref{lem:cS}, which is required for the endpoint case $p=2\beta/(2\beta-1)$ considered below.

The abstract framework developed in this paper encompasses a wide  class of operators arising in different geometric and analytic  settings. Besides the classical Laplacian on Euclidean spaces,  our framework covers Dirichlet and Robin Laplacians, uniformly  elliptic operators, and Schr\"odinger operators with suitable  potentials. Of particular interest is the sub-Laplacian on the  Heisenberg group $\mathbb H^n$, where the homogeneous dimension,  rather than the topological dimension, determines the decay rates  and the corresponding Fujita-type threshold. More generally, our  framework accommodates sub-Laplacians on stratified Lie groups  and positive Rockland operators on graded Lie groups under  appropriate assumptions. It also extends to Laplace--Beltrami  operators on certain Riemannian manifolds, Laplacians on fractal  spaces such as the Sierpinski gasket, and fractional powers of non-negative self-adjoint operators satisfying suitable heat  kernel estimates. These examples illustrate the generality of  our approach beyond the classical Euclidean setting. We refer  to Section \ref{sec:examples} for a detailed discussion.

\medskip
 Now, we briefly describe the main results of this paper. 
We first state the result for the linear problem
\begin{equation}\label{Linear}
	\begin{cases}
		\partial_t^2 u + Au + \partial_t u +\partial_t A u = 0,
		\quad &(t,x) \in (0,\infty) \times X,\\
		u(0,x) = u_0(x),\quad \partial_t u(0,x) = u_1(x),\quad &x\in X.
\end{cases}\end{equation}
The solution to the linear problem \eqref{Linear}  is given by $$u_A(t):= \D_0(t,A)u_0 +\D_1(t,A)u_1,$$ we refer to Section \ref{sec:linear} for its derivation.
 The following result describes the linear estimates and diffusion phenomenon for the linear problem \eqref{Linear}.

\begin{thm}\label{thm:linear}
	Suppose that Assumption \ref{assum:A} holds. Let $q\in[1,2]$, $k\in\{0,1\}$ and $s\ge0$, and let $u_0\in L^q(X)\cap H^{s}(A)$ and $u_1\in L^q(X)\cap H^{\max\{s+2k-2,0\}}(A)$. Then the solution $u_A$ of \eqref{Linear} satisfies
	\begin{align}\label{lin-decay}
		\|\partial_t^k A^{\frac{s}{2}} u_A(t)\|_{L^2}
		\lesssim & \jb{t}^{-\gamma_q-k-\frac{s}{2}}\left ( \|u_0\|_{L^q}+ \|u_1\|_{L^q} \right)  + e^{-t}\left(\|u_0\|_{H^{s}(A)} + \|u_1\|_{H^{s+2k-2}(A)}\right)
	\end{align}
	for any $t\ge0$.  If, in addition, if  $u_0,u_1\in H^{s+2k}(A)$, then
	\begin{equation}\label{lin-diffusion}
		\begin{split}
			\big\|\partial_t^k A^{\frac{s}{2}} \big(u_A(t)-e^{-tA}(u_0+u_1)\big)\big\|_{L^2}&
			\lesssim \jb{t}^{-\gamma_q-k-1-\frac{s}{2}}\left ( \|u_0\|_{L^q}+ \|u_1\|_{L^q} \right)\\
			&+ e^{-t}\left(\|u_0\|_{H^{s+2k}(A)} + \|u_1\|_{H^{s+2k}(A)}\right)
		\end{split}
	\end{equation}
	for any $t\ge 0$, where $ \gamma_q := 2\beta\left(\frac1q-\frac12\right).$ 
\end{thm}

	\begin{rem}
	By Lemma \ref{lem:LpLq}, we can see  that  $$\|\partial_t^kA^{\frac s2}e^{-tA}(u_0+u_1)\|_{L^2}\lesssim t^{-\gamma_q-k-\frac s2}\|u_0+u_1\|_{L^q}.$$ Thus, the  estimate \eqref{lin-diffusion} shows that $u_A(t)$ behaves like the solution of the heat equation $$\partial_t v+Av=0$$  with initial data $u_0+u_1$, with an additional decay factor $\jb{t}^{-1}$ for the difference.  
	\end{rem}

		\begin{rem}
			\begin{itemize}
				\item  In particular,  if we let  $X=\R^n$ and $A=-\Delta$, so that $\beta=\frac n4$, $A^{\frac s2}=|\nabla|^s$, and $\gamma_q=\frac n2(\frac1q-\frac12)$, then  \eqref{lin-decay} with  $q=1$ gives precisely the decay rates known in $\R^n$; see \cite{IkeSaw-2016,IkeTak-2017,DAb-2017}.
				
				\item More precisely, for initial data in $L^r$ with $1\le r\le2$, Propositions \ref{prop:D0}, \ref{D_1 estimate}, and \ref{prop:diffusion} recover the estimates for the evolution operators $K_0(t)$ and $K_1(t)$, as well as those for $K_j(t)-e^{t\Delta}$ in the euclidean setting, established in \cite[Lemmas 4.2--4.5]{IkeTak-2017}. The only difference is that, in \cite{IkeTak-2017}, some of the derivatives in the low-frequency estimates may also be placed on the initial data. In fact, in the Euclidean setting, the low-frequency part of our analysis agrees with the corresponding Fourier-side analysis, since the characteristic roots are $-1$ and $-|\xi|^2$. The high-frequency analysis also gives the same gain of two derivatives for $u_1$ due to the viscoelastic damping. Moreover, \eqref{lin-diffusion} with $q=1$ gives
				\[
				\|u_A(t)-e^{t\Delta}(u_0+u_1)\|_{L^2}\lesssim\jb{t}^{-\frac n4-1}\big(\|u_0\|_{L^1\cap L^2}+\|u_1\|_{L^1\cap L^2}\big).
				\]
				This shows the first-order diffusion phenomenon with the additional decay factor $\jb{t}^{-1}$. 
				
				\item 
				In $\R^n$, the asymptotic profile can be refined further. If the initial data belong to a suitable weighted $L^1$ space, then $e^{t\Delta}(u_0+u_1)$ can be replaced by
				$
				\left(\int_{\R^n}(u_0+u_1)\,dx\right)G_t,
				$
				where $G_t$ denotes the Gauss kernel; see \cite{IkeSaw-2016}. The corresponding result for the nonlinear problem was established in \cite{IkeTak-2017}. This refinement relies on the translation-invariant structure of $\R^n$ and on the moments of the initial data, and therefore has no direct analogue for a general operator $A$ on a measure space. In the abstract setting, the heat evolution $e^{-tA}(u_0+u_1)$ is thus the natural asymptotic profile.
				
			\item 	Finally, we point out two differences between the Euclidean and abstract settings. First, the above decay rates are known to be optimal in $\R^n$, for example when
				\[
				\int_{\R^n}(u_0+u_1)\,dx\ne0,
				\]
				whereas in the abstract setting we prove only upper bounds. Second, $L^1$--$L^1$ estimates and, more generally, $L^r$--$L^q$ estimates are available in $\R^n$ \cite{DAb-2017}, while Theorem \ref{thm:linear} measures the solution in $L^2$. Estimates in $L^r$ for $r>2$ follow from Lemmas \ref{lem:GN} and \ref{lem:cS}; however, estimates in $L^r$ for $r<2$ are not available under Assumption \ref{assum:A} alone.
			\end{itemize}
		\end{rem}

\medskip

We now state the main result for the nonlinear problem. For $T>0$, we define
\[
Z(T):=C([0,T];H^1(A))\cap C^1([0,T];L^2(X)).
\]
A function $u\in Z(T)$ is said to be a \emph{mild solution} of \eqref{ndw} on $[0,T]$ if it satisfies
\begin{equation}\label{mild}
	u(t)=\D_0(t,A)u_0+\D_1(t,A)u_1
	+\int_0^t\D_1(t-\tau,A)F(u(\tau))\,d\tau,
	\qquad t\in[0,T].
\end{equation}
Let $q$ and $p$   satisfies the following conditions 
\begin{equation}\label{supercritical}
	p>1+\frac{1}{2\beta},\quad
	\frac{2}{p}<2\beta(p-1),
	\quad
	\text{and}
	\quad
	q\in\left[
	\max\left\{1,\frac{2}{p}\right\},
	\min\{2,2\beta(p-1)\}
	\right],
\end{equation}
together with the additional restriction
\begin{equation}\label{additional-assumintro}
	p\le\frac{2\beta}{2\beta-1}
	\quad\text{if }\beta>\frac12.
\end{equation}

 For $q$ and $p$ satisfying \eqref{supercritical}, we introduce the following three quantities, which are used throughout the paper:
\begin{equation}\label{def:kappa-rho-delta}
	\kappa := \max\Big\{1,\frac2p\Big\},\qquad
	\rho:=\frac{2\beta(p-1)}{q},\qquad
	\delta:=
	\begin{cases}
		0 &\text{if } q < 2\beta (p-1)\quad(\text{i.e. }\rho>1),\\
		1 &\text{if } q = 2\beta (p-1)\quad(\text{i.e. }\rho=1).
	\end{cases}
\end{equation}
The number $\rho$ measures how far $p$ is above the Fujita-type exponent: since $q\le 2\beta(p-1)$, we always have $\rho\ge1$, and $\rho=1$ exactly at the endpoint $p=1+\frac q{2\beta}$. 

The following result proves the small data global existence for the semilinear problem \eqref{ndw}.
\begin{thm}\label{thm:sdge}
	Suppose that $A$ satisfies Assumptions \ref{assum:A} and \ref{assum:B}. Let $q\in[1,2]$ and $p\in(1,\infty)$ satisfy \eqref{supercritical} and \eqref{additional-assumintro}. Then there exists a constant $\ep_0>0$, depending on $A$, $\beta$, $p$, and $q$, such that the following holds. If the initial data
	$ 
	(u_0,u_1)\in(H^1(A)\cap L^q(X))\times(L^2(X)\cap L^q(X))
	$ 
	satisfy
	\[
	I_0=I_0(u_0,u_1)
	:=\|u_0\|_{L^q}+\|u_0\|_{H^1(A)}
	+\|u_1\|_{L^q}+\|u_1\|_{L^2}
	\le\ep_0,
	\]
	then the Cauchy problem \eqref{ndw} admits a unique global mild solution
	\[
	u\in C([0,\infty);H^1(A))\cap C^1([0,\infty);L^2(X)).
	\]
	Moreover, the solution satisfies
	\begin{equation}\label{global-est}
		\jb{t}^{\gamma_q}\|u(t)\|_{L^2}
		+\jb{t}^{\gamma_q+\frac12}\|A^{\frac12}u(t)\|_{L^2}
		+\jb{t}^{\gamma_q+1}(\log(2+t))^{-\delta}
		\|\partial_tu(t)\|_{L^2}
		\lesssim I_0
	\end{equation}
	for all $t\ge0$, where
	\[
	\delta=
	\begin{cases}
		0, & q<2\beta(p-1),\\
		1, & q=2\beta(p-1).
	\end{cases}
	\]
	In addition,
	\begin{equation}\label{global-Lr}
		\|u(t)\|_{L^r}
		\lesssim
		\jb{t}^{-2\beta(\frac1q-\frac1r)}I_0,
		\qquad t\ge0,
	\end{equation}
	for every $r\in[2,\infty]$ satisfying $ 
	\beta\left(\frac12-\frac1r\right)\le\frac14
	$ and $ 
(r,\beta)\neq\left(\infty,\frac12\right).$ 
\end{thm}

	\begin{rem}
		\begin{itemize}
			\item Comparing Theorem \ref{thm:sdge} with the results of \cite{IkeTak-2017} in the Euclidean setting, we  let $X=\R^n$ and $A=-\Delta$, so that $\beta=\frac n4$. Consider the case $n=1,2$ and $q=1$. Since $\beta\le\frac12$, condition \eqref{supercritical} reduces to $ 
			p>1+\frac2n.$ 
			Indeed, $p>1+\frac2n\ge2$ implies that $\max\{1,\frac2p\}=1$. Therefore, Theorem \ref{thm:sdge} gives global existence precisely for $
			p>p_F=1+\frac2n.
			$ 
			
			\item  			
		  We do not address the corresponding blow-up problem for $p<1+\frac{2q}{n}$. For the purely frictional damped wave equation, such a blow-up result is known; see \cite{IIOW-2019}.
			
			\item 
			When $n\ge3$,  our result is not sharp due to the  restrictions arise from working in the energy space. 
			\begin{itemize}
				\item The first is the upper bound
				$ 
				p\le\frac{n}{n-2},
				$
				due to the    $H^1\hookrightarrow L^{2p}$ embedding. 
				\item The second is the lower bound
			$ 
				q\ge\frac2p,
				$
				which is needed to estimate $|u|^p$ in $L^\kappa$ using $L^r$-norms with $r\ge2$. 
			\end{itemize}  
            \item 	Removing these restrictions would require either initial data with higher regularity or estimates for the solution in $L^r$ with some $r<2$, such as the $L^1$--$L^1$ estimates established in \cite{DAb-2017}. Such estimates are not available under Assumption \ref{assum:A} alone.
			 
			\item Condition \eqref{additional-assumintro} is used only to ensure the embedding $H^1(A)\hookrightarrow L^{2p}(X)$ established in Lemma \ref{lem:embedding}. This embedding guarantees that $F(u)\in L^2(X)$ whenever $u\in H^1(A)$. Moreover, owing to the viscoelastic damping, the evolution operators $\D_0(t,A)$ and $\D_1(t,A)$ are bounded on the energy space $H^1(A)\times L^2(X)$ and decay exponentially at high frequencies; see Lemma \ref{lem:pointwise}. Consequently, no regularity beyond the energy space is imposed on the initial data. This is in contrast to the purely frictional case considered in \cite{ITW-2021}.
		\end{itemize}
		
	\end{rem}

We next establish the diffusion phenomenon for the global solution obtained in Theorem \ref{thm:sdge}. More precisely, we show that, as $t\to\infty$, the solution is asymptotically approximated by the solution of the corresponding linear or nonlinear heat equation.

\begin{thm}\label{thm:diffusion}
	Under the assumptions of Theorem \ref{thm:sdge}, let $u$ be the global solution corresponding to initial data satisfying $I_0\le\ep_0$, and set
	\[
	\kappa:=\max\left\{1,\frac2p\right\},
	\qquad
	\rho:=\frac{2\beta(p-1)}{q}.
	\]
	Then the following statements hold.
	\begin{enumerate}
		\item[(i)] For every $t\ge0$,
		\begin{equation}\label{nl-diffusion}
			\Big\|u(t)-e^{-tA}(u_0+u_1)
			-\int_0^t e^{-(t-\tau)A}F(u(\tau))\,d\tau\Big\|_{L^2}
			\lesssim
			\jb{t}^{-\gamma_q-1}(\log(2+t))^{\delta}I_0,
		\end{equation}
		where $\delta$ is defined as in Theorem \ref{thm:sdge}.

		\item[(ii)] Suppose, in addition, that
		\begin{equation}\label{profile-cond}
			2\beta\left(\frac pq-\frac1\kappa\right)>1.
		\end{equation}
		Then the integral
		\(
		\int_0^\infty F(u(\tau))\,d\tau
		\)
		converges in $L^\kappa(X)\cap L^2(X)$. Define
		\[
		M:=u_0+u_1+\int_0^\infty F(u(\tau))\,d\tau.
		\]
		Then, for every $(k,s)\in\{(0,0),(0,1),(1,0)\}$, we have 
		\begin{equation}\label{nl-profile}
			\|\partial_t^kA^{\frac s2}(u(t)-e^{-tA}M)\|_{L^2}
			\lesssim
			\jb{t}^{-\gamma_q-k-\frac s2-\eta}
			\log(2+t)\,I_0,
			\qquad t\ge1,
		\end{equation}
		where $\eta:=\min\{1,\rho-1\}>0.$
	\end{enumerate}
\end{thm}
The estimate \eqref{nl-profile} shows that $e^{-tA}M$ gives the leading asymptotic profile of $u(t)$ as $t\to\infty$. Thus, the effect of the nonlinearity is reflected only in the modification of the ``mass'' from $u_0+u_1$ to $M$.

	\begin{rem}\label{rem:fourth}
	It is also natural to consider the decay of $\|A^{\frac12}\partial_t u(t)\|_{L^2}$. If only $u_1\in L^2(X)$ is assumed, this quantity is generally unbounded near $t=0$  when $\sigma(A)$ is unbounded.  
		In the Euclidean setting $X=\R^n$ and $A=-\Delta$, Ikehata and Takeda \cite[Theorems 1.1 and 1.3]{IkeTak-2017} proved that
		\[
		\|\partial_t\nabla u(t)\|_{L^2}
		\lesssim t^{-\frac n4-\frac32},
		\]
		and, under the additional assumption $u_1\in H^1$, that
		\[
		\|\partial_t\nabla u(t)\|_{L^2}
		\lesssim (1+t)^{-\frac n4-\frac32}.
		\]
		Their argument relies on estimating $\nabla f(u)$ by means of the chain rule and dimension-dependent Sobolev embeddings. For a general operator $A$, however, a corresponding estimate for $A^{\frac12}F(u)$ is not available.
	\end{rem}
The remainder of the paper is organized as follows. In Section \ref{sec:prelim}, we collect $L^{q_1}$--$L^{q_2}$ estimates for the heat semigroup and establish Sobolev-type inequalities associated with $A$. In Section \ref{sec:linear}, we derive decay estimates for the evolution operators $\D_0$ and $\D_1$ and prove Theorem \ref{thm:linear}. Section \ref{sec:local} is devoted to the local well-posedness of \eqref{ndw}. Theorems \ref{thm:sdge} and \ref{thm:diffusion} are proved in Section \ref{sec:proof}, and several examples are presented in Section \ref{sec:examples}.

\section{Preliminaries}\label{sec:prelim}

In this section, we recall and collect the estimates for the heat semigroup and the Sobolev-type inequalities associated with the self-adjoint operator $A$ on $L^2(X)$. For a detailed study on this topic under Assumptions \ref{assum:A} and \ref{assum:B}, we refer to  \cite[Section 3]{ITW-2021} (see also \cite{IT-2019}). 

\begin{lem}{\cite[Lemma 3.1]{ITW-2021}}\label{lem:LpLq}
	Let $\gamma\ge0$ and $1\le q_1 \le 2 \le q_2 \le \infty$. Then under the  assumption \ref{assum:A},
	\begin{equation}\label{LpLq_1}
		\|A^{\gamma}e^{-tA}f\|_{L^{q_2}} \lesssim t^{-2\beta(\frac{1}{q_1}-\frac{1}{q_2}) -\gamma}\|f\|_{L^{q_1}}
	\end{equation}
	for any $t>0$ and $f\in L^{q_1}(X)\cap L^2(X)$. In particular,   for $k\in\Nt\cup\{0\}$ and $s\ge0$ $$\|\partial_t^k A^{\frac s2}e^{-tA}\|_{L^{q_1}\to L^{q_2}}\lesssim t^{-2\beta(\frac{1}{q_1}-\frac{1}{q_2})-k-\frac s2}.$$
\end{lem}
  
\begin{lem}[Gagliardo--Nirenberg inequality, {\cite[Lemma 3.3]{ITW-2021}}]\label{lem:GN}
	Let $r \in [2,\infty]$ with $\beta ( \frac12 - \frac1r ) < \frac14$, and set $\theta := 4\beta(\frac12-\frac1r)\in[0,1)$.
	Then under the  assumption \ref{assum:A}, we have
	\begin{equation}\label{GN}
		\|f\|_{L^r} \lesssim  \|f\|_{L^2}^{1-\theta} \|A^{\frac12}f\|_{L^2}^{\theta}
	\end{equation}
	for any $f \in H^1(A)$.
\end{lem}

\begin{lem}[Critical Sobolev inequality, {\cite[Lemma 3.4]{ITW-2021}}]\label{lem:cS}
	Suppose that Assumptions \ref{assum:A} and \ref{assum:B} hold, and
	let $\beta > 1/2$. Then
	\begin{equation}\label{c-Sobolev}
		\|f\|_{L^\frac{4\beta}{2\beta-1}} \lesssim  \|A^{\frac12}f\|_{L^2}
	\end{equation}
	for any $f\in H^1(A)$.
\end{lem}

Combining Lemmas \ref{lem:GN} and \ref{lem:cS} we obtain the following embedding.

\begin{lem}\label{lem:embedding}
	Suppose that Assumptions \ref{assum:A} and \ref{assum:B} hold. Let $r\in[2,\infty]$ satisfy $\beta(\frac12-\frac1r)\le\frac14$ and $(r,\beta)\ne(\infty,\frac12)$. Then, we have $$\|f\|_{L^r}\lesssim\|f\|_{H^1(A)}$$ for $f\in H^1(A)$. In particular, if $p>1$ satisfies \eqref{additional-assum}, then $H^1(A)\hookrightarrow L^{r}(X)$ for every $r\in[2,2p]$.
\end{lem}
\begin{proof}
	Let $f\in H^1(A)$. By the spectral theorem,
	\[
	\|f\|_{L^2}^2+\|A^{\frac12}f\|_{L^2}^2=\int_{\sigma(A)}(1+\lambda)\,d\|E_A(\lambda)f\|_{L^2}^2=\|f\|_{H^1(A)}^2,
	\]
	so that $\|f\|_{L^2}\le\|f\|_{H^1(A)}$ and $\|A^{\frac12}f\|_{L^2}\le\|f\|_{H^1(A)}$. If $\beta(\frac12-\frac1r)<\frac14$, then $\theta=4\beta(\frac12-\frac1r)\in[0,1)$, and \eqref{GN} gives
	$\|f\|_{L^r}\lesssim\|f\|_{H^1(A)}^{1-\theta}\|f\|_{H^1(A)}^{\theta}=\|f\|_{H^1(A)}$.
	Assume next that $\beta(\frac12-\frac1r)=\frac14$, that is, $\frac12-\frac1r=\frac1{4\beta}$. Since $\frac12-\frac1r\le\frac12$, this forces $\beta\ge\frac12$; if $\beta=\frac12$, then $r=\infty$, which is excluded. Hence $\beta>\frac12$ and $\frac1r=\frac12-\frac1{4\beta}=\frac{2\beta-1}{4\beta}$, i.e.\ $r=\frac{4\beta}{2\beta-1}$, and \eqref{c-Sobolev} gives $\|f\|_{L^r}\lesssim\|A^{\frac12}f\|_{L^2}\le\|f\|_{H^1(A)}$.

	For the last statement, note that $r\mapsto\beta(\frac12-\frac1r)$ is increasing on $[2,2p]$. If $\beta\le\frac12$, then $\beta(\frac12-\frac1r)<\frac\beta2\le\frac14$ for every finite $r$, so every $r\in[2,2p]$ is admissible. If $\beta>\frac12$, every $r\in[2,2p]$ is admissible if and only if $\beta(\frac12-\frac1{2p})\le\frac14$, that is, $\frac{p-1}{p}\le\frac1{2\beta}$, which is equivalent to $p(2\beta-1)\le2\beta$, i.e.\ to \eqref{additional-assum}.
\end{proof}

\section{Linear estimates}\label{sec:linear}
This section is devoted to study the linear decay estimates for the system \eqref{Linear}. 
Applying the spectral decomposition \eqref{Spectral} of $A$ to \eqref{Linear}, we obtain the characteristic equation
\[
\tau^2+(1+\lambda)\tau+\lambda=(\tau+1)(\tau+\lambda)=0,
\]
whose roots are $-1$ and $-\lambda$.  Thus the solution admits the representation
\begin{equation}\label{eq:formula}
	u_A(t)=\D_0(t,A)u_0+\D_1(t,A)u_1,
\end{equation}
with $$\D_i(t,A):=\int_{\sigma(A)}\D_i(t,\lambda)\,dE_A(\lambda),
	\quad i=0,1,$$
where, for $\lambda\ne1$, we have 
\begin{align}\label{D_0, D_1}
    \D_0(t,\lambda):=\frac{e^{-t\lambda}-\lambda e^{-t}}{1-\lambda} \quad
\text{and}\quad
\D_1(t,\lambda):=\frac{e^{-t\lambda}-e^{-t}}{1-\lambda}.
\end{align}
Note that the apparent singularity at $\lambda=1$ is removable, and the corresponding values are
\[
\D_0(t,1)=(1+t)e^{-t}
\quad
\text{and}\quad \D_1(t,1)=te^{-t}.
\]
For $k\in\Nt$ and $\lambda\ne1$, direct differentiation gives us
\begin{align}\label{D_0}
	&\partial_t^k\D_0(t,\lambda)
	=
	\frac{(-\lambda)^ke^{-t\lambda}+(-1)^{k+1}\lambda e^{-t}}{1-\lambda},\\
	&\partial_t^k\D_1(t,\lambda)
	=
	\frac{(-\lambda)^ke^{-t\lambda}+(-1)^{k+1}e^{-t}}{1-\lambda}.
\end{align}
 We shall also use the identities
\begin{equation}\label{identities}
	\D_0=\partial_t\D_1+(1+\lambda)\D_1,
	\quad
	\partial_t\D_0=-\lambda\D_1,
	\quad \text{and}~~
	\D_0(t,\lambda)-e^{-t\lambda}=\lambda\D_1(t,\lambda).
\end{equation}
Indeed, for $\lambda\ne1$, we have
\[
\begin{aligned}
\partial_t\D_1+(1+\lambda)\D_1
&=
\frac{-\lambda e^{-t\lambda}+e^{-t}
+(1+\lambda)(e^{-t\lambda}-e^{-t})}{1-\lambda}\\
&=
\frac{e^{-t\lambda}-\lambda e^{-t}}{1-\lambda}
=\D_0,
\end{aligned}
\]
as well as
\[
\partial_t\D_0
=
\frac{-\lambda e^{-t\lambda}+\lambda e^{-t}}{1-\lambda}
=
-\lambda\D_1, 
\]
and
\[
\D_0-e^{-t\lambda}
=
\frac{e^{-t\lambda}-\lambda e^{-t}-(1-\lambda)e^{-t\lambda}}{1-\lambda}
=
\frac{\lambda(e^{-t\lambda}-e^{-t})}{1-\lambda}
=
\lambda\D_1.
\]
The identities at $\lambda=1$ follow by continuity.  For $\theta\in[0,1]$, set $\mu_\theta:=1-\theta+\theta\lambda. $ 
Since
\[
\frac{d}{d\theta}e^{-t\mu_\theta}
=
-t(\lambda-1)e^{-t\mu_\theta},
\]
integration with respect to $\theta$ over $[0,1]$ yields the following   integral representation of $\D_1$:
\[
e^{-t\lambda}-e^{-t}
=
-t(\lambda-1)\int_0^1e^{-t\mu_\theta}\,d\theta,
\]
consequently,
\[
\D_1(t,\lambda)
=
t\int_0^1e^{-t\mu_\theta}\,d\theta.
\]
Differentiating under the integral sign, for all $\lambda\ge0$, we obtain
\begin{equation}\label{D1-integral}
	\partial_t\D_1(t,\lambda)
	=
	\int_0^1(1-t\mu_\theta)e^{-t\mu_\theta}\,d\theta.
\end{equation}

To estimate the evolution operators, we decompose the spectrum of $A$ into low, middle, and high-frequency regions:
\[
\sigma(A)=\sigma_L(A)\cup\sigma_M(A)\cup\sigma_H(A),
\]
where
\[
\sigma_L(A):=\sigma(A)\cap\left[0,\frac12\right],
\qquad
\sigma_M(A):=\sigma(A)\cap\left(\frac12,3\right],
\qquad
\sigma_H(A):=\sigma(A)\cap(3,\infty).
\]
\begin{lem}[Pointwise bounds]\label{lem:pointwise}
	Let $t\ge0$ and $k\in\{0,1\}$. Then the following estimates hold.
	\begin{enumerate}
		\item[(i)] If $\lambda\in[0,\frac12]$, then
		\begin{align*}
		   & |\partial_t^k\D_0(t,\lambda)|
		\le 2\big(\lambda^ke^{-t\lambda}+\lambda e^{-t}\big),\\
	&	\ 
		|\partial_t^k\D_1(t,\lambda)|
		\le 2\big(\lambda^ke^{-t\lambda}+e^{-t}\big).
		\end{align*}

		\item[(ii)] If $\lambda\in(\frac12,3]$, then
		\[
		|\partial_t^k\D_i(t,\lambda)|
		\le 7(1+t)e^{-\frac t2},
		\qquad i=0,1.
		\]

		\item[(iii)] If $\lambda>3$, then
		\[
		|\partial_t^k\D_0(t,\lambda)|\le 3e^{-t},
		\qquad
		|\D_1(t,\lambda)|\le 3\lambda^{-1}e^{-t},
		\qquad
		|\partial_t\D_1(t,\lambda)|\le 2e^{-t}.
		\]
	\end{enumerate}
	In particular, there exists a constant $C>0$ such that
	\[
|\D_0(t,\lambda)|+|\partial_t\D_0(t,\lambda)|
	+(1+\lambda)|\D_1(t,\lambda)|
	+|\partial_t\D_1(t,\lambda)|
	\le C
	\]
	for all $t,\lambda\ge0$.
\end{lem}
\begin{proof}
	\underline{\textbf{Case $\lambda\in[0,\frac12]$:}}  Since $1-\lambda\ge\frac12$,   using \eqref{D_0} for $k=1$ and the definitions of $\D_0$ and $\D_1$ from \eqref{D_0, D_1} for $k=0$, we obtain
	\[
	|\partial_t^k\D_0(t,\lambda)|
	\le2\big(\lambda^ke^{-t\lambda}+\lambda e^{-t}\big),
	\qquad
	|\partial_t^k\D_1(t,\lambda)|
	\le2\big(\lambda^ke^{-t\lambda}+e^{-t}\big).
	\]

		\underline{\textbf{Case $\lambda\in(\frac12,3]$:}} For every $\theta\in[0,1]$, the quantity
$ 	\mu_\theta=1-\theta+\theta\lambda$
	is a convex combination of $1$ and $\lambda$, and therefore $\mu_\theta\in[\frac12,3]$. It follows from \eqref{D1-integral} that $ 
	0\le\D_1(t,\lambda)\le te^{-\frac t2}$ 	and 
	\[
	|\partial_t\D_1(t,\lambda)|
	\le\int_0^1(1+t\mu_\theta)e^{-t\mu_\theta}\,d\theta
	\le(1+3t)e^{-\frac t2}.
	\]
	Using \eqref{identities} and the fact that $1+\lambda\le4$, we further obtain
	\[
	\begin{aligned}
	|\D_0(t,\lambda)|
	&\le|\partial_t\D_1(t,\lambda)|
	+(1+\lambda)|\D_1(t,\lambda)|
	\le(1+7t)e^{-\frac t2},
	\end{aligned}
	\]
	and
	\[
	|\partial_t\D_0(t,\lambda)|
	=\lambda|\D_1(t,\lambda)|
	\le3te^{-\frac t2}\le(1+7t)e^{-\frac t2}
	\]
	 and this proves  (ii).

\underline{\textbf{Case $ \lambda>3$:}} Since $ 
	\lambda-1\ge\frac23\lambda,$ then  
	$ 
	\frac1{\lambda-1}\le\frac3{2\lambda}\le\frac12,
$ and $
	\frac{\lambda}{\lambda-1}\le\frac32.
$  Moreover, $e^{-t\lambda}\le e^{-3t}\le e^{-t}$. Then
	\[
	\begin{aligned}
	|\D_1(t,\lambda)|
	&\le\frac{e^{-t\lambda}+e^{-t}}{\lambda-1} \le\frac{3}{2\lambda}\,2e^{-t}
	=3\lambda^{-1}e^{-t},
	\end{aligned}
	\]
	\[
	\begin{aligned}
	|\partial_t\D_1(t,\lambda)|
	&\le\frac{\lambda e^{-t\lambda}+e^{-t}}{\lambda-1} \le\frac32e^{-3t}+\frac12e^{-t}
	\le2e^{-t},
	\end{aligned}
	\]
	and
	\[
	\begin{aligned}
	|\D_0(t,\lambda)|
	&\le\frac{e^{-t\lambda}+\lambda e^{-t}}{\lambda-1} \le\frac12e^{-3t}+\frac32e^{-t}
	\le2e^{-t}.
	\end{aligned}
	\]
	In addition, \eqref{identities} gives
	\[
	|\partial_t\D_0(t,\lambda)|
	=\lambda|\D_1(t,\lambda)|
	\le3e^{-t}
	\]
	and this proves (iii).
 Moreover, the estimates obtained in (i)--(iii) are uniform for $t\ge0$. Indeed, in the low-frequency region one can  use $\lambda\le\frac12$, while in the middle-frequency region, we use $ 
	\sup_{t\ge0}(1+t)e^{-\frac t2}<\infty.$ 
	In the high-frequency region, since $\lambda>3$, we have
	\[
	(1+\lambda)|\D_1(t,\lambda)|
	\le3\frac{1+\lambda}{\lambda}e^{-t}
	\le4.
	\]
Using all these uniform estimates, for all $t,\lambda\ge0$, we get \[
|\D_0(t,\lambda)|+|\partial_t\D_0(t,\lambda)|
	+(1+\lambda)|\D_1(t,\lambda)|
	+|\partial_t\D_1(t,\lambda)|
	\le C.
	\]
	 
\end{proof}
\begin{lem}[Low and middle frequencies]\label{lem:lowmid}
	Suppose that Assumption \ref{assum:A} holds,  $C_0>0$, and let $q\in[1,2]$.
	\begin{enumerate}
		\item[(i)] Let $\gamma\ge0$, $c\in(0,1]$, and $C_0>0$. Suppose that $m(t,\cdot)$ is a Borel function supported in $[0,\frac12]$ and satisfies
		\[
		|m(t,\lambda)|
		\le C_0\big(\lambda^\gamma e^{-c\lambda t}+e^{-ct}\big).
		\]
		Then
		\[
		\|m(t,A)f\|_{L^2}
		\lesssim
		\jb{t}^{-\gamma-\gamma_q}\|f\|_{L^q}
		\]
		for all $t\ge0$ and $f\in L^q(X)\cap L^2(X)$, where $ 
\gamma_q=2\beta\left(\frac1q-\frac12\right).
$ 

		\item[(ii)]Suppose that $m(t,\cdot)$ is a Borel function supported in $(\frac12,3]$ and satisfies
		\[
		|m(t,\lambda)|\le C_0(1+t)e^{-\frac t2}.
		\]
		Then
		\[
		\|m(t,A)f\|_{L^2}
		\lesssim
		e^{-\frac t4}\|f\|_{L^q}
		\]
		for all $t\ge0$ and $f\in L^q(X)\cap L^2(X)$.
	\end{enumerate}
\end{lem}

\begin{proof}
Since $m(t,\cdot)$ is bounded, the operator $m(t,A)$ is bounded on $L^2(X)$. Let $f\in L^q(X)\cap L^2(X)$ and set $ 
	\eta:=1+\frac{ct}{2}. $ 
	Since $m(t,\cdot)$ is supported in $[0,\frac12]$, the function $ 
	\widetilde m(t,\lambda):=m(t,\lambda)e^{\eta\lambda}$ 
	is bounded. The functional calculus therefore gives
	\[
	m(t,A)f=\widetilde m(t,A)e^{-\eta A}f,
	\]
	and hence
	\[
	\|m(t,A)f\|_{L^2}
	\le
	\sup_{\lambda\in[0,\frac12]}
	|\widetilde m(t,\lambda)|
	\|e^{-\eta A}f\|_{L^2}.
	\]
	For $\lambda\in[0,\frac12]$, we have
$ 
	\eta\lambda
	=
	\lambda+\frac{c\lambda t}{2}
	\le
	\frac12+\frac{c\lambda t}{2}
	$ 
	and $
	\frac{c\lambda t}{2}\le\frac{ct}{4}.$ 
Now using the assumption, we have
	\[
	\begin{aligned}
	|\widetilde m(t,\lambda)|
	&\le
	C_0e^{\frac12}
	\left(
	\lambda^\gamma e^{-c\lambda t+\frac{c\lambda t}{2}}
	+e^{-ct+\frac{ct}{4}}
	\right)\\
	&=
	C_0e^{\frac12}
	\left(
	\lambda^\gamma e^{-\frac{c\lambda t}{2}}
	+e^{-\frac{3ct}{4}}
	\right).
	\end{aligned}
	\]
	If $0\le t\le1$, the right-hand side of the above expression  is bounded uniformly in $\lambda$. If $t\ge1$, then
$ 
	\sup_{\lambda\ge0}
	\lambda^\gamma e^{-\frac{c\lambda t}{2}}
	\lesssim t^{-\gamma}
$ 
	and $ 
	e^{-\frac{3ct}{4}}\lesssim t^{-\gamma}.
$  Thus, in both cases,
	\[
	\sup_{\lambda\in[0,\frac12]}
	|\widetilde m(t,\lambda)|
	\lesssim
	\jb{t}^{-\gamma}.
	\]
 On the other hand, Lemma \ref{lem:LpLq}, applied with $\gamma=0$, $q_1=q$, and $q_2=2$, yields
	\[
	\|e^{-\eta A}f\|_{L^2}
	\lesssim
	\eta^{-\gamma_q}\|f\|_{L^q}, \quad 
\gamma_q=2\beta\left(\frac1q-\frac12\right).
	\]
	Since $c\in(0,1]$, we have $ 
	\eta=1+\frac{ct}{2}
	\ge\frac{c}{2}(1+t)
	\ge\frac{c}{2}\jb{t}.
	 $ Now combining the preceding estimates, we obtain
	\[
	\|m(t,A)f\|_{L^2}
	\lesssim
	\jb{t}^{-\gamma-\gamma_q}\|f\|_{L^q},
	\]
	and this completes the proof of (i). To prove (ii), let us consider
	$ 
	\tilde m(t,\lambda):=m(t,\lambda)e^\lambda.
	$ 
	Then $ 
	m(t,A)f=\tilde m(t,A)e^{-A}f.$ 
	Since $m(t,\cdot)$ is supported in $(\frac12,3]$, we have
	\[
	|\widehat m(t,\lambda)|
	\le
	e^3C_0(1+t)e^{-\frac t2}
	\lesssim
	e^{-\frac t4},
	\]
	where we used the fact that $ 
	\sup_{t\ge0}(1+t)e^{-\frac t4}<\infty.$ 
	Moreover, Lemma \ref{lem:LpLq}, applied at time $t=1$, gives $ 
	\|e^{-A}f\|_{L^2}
	\lesssim
	\|f\|_{L^q},
$ 
	and consequently, it follows that
	\[
	\|m(t,A)f\|_{L^2}
	\lesssim
	e^{-\frac t4}\|f\|_{L^q}.
	\]
\end{proof}

\begin{prop}\label{prop:D0}
	Suppose that Assumption \ref{assum:A} holds. Let $q\in[1,2]$, $s\ge0$, and $k\in\{0,1\}$. Then
	\begin{equation}\label{K0}
		\|\partial_t^k A^{\frac{s}{2}}\D_0(t,A)f\|_{L^2}
		\lesssim
		\jb{t}^{-\gamma_q-k-\frac{s}{2}}\|f\|_{L^q}
		+e^{-t}\|f\|_{H^s(A)}
	\end{equation}
	for all $t\ge0$ and $f\in L^q(X)\cap H^s(A)$,  where $ 
\gamma_q=2\beta\left(\frac1q-\frac12\right).
$ 
\end{prop}

\begin{proof}
 Let $f\in H^s(A)$. For $h\ne0$, the mean value theorem gives
	\[
	\frac{\lambda^{\frac s2}\D_0(t+h,\lambda)
	-\lambda^{\frac s2}\D_0(t,\lambda)}{h}
	=
	\lambda^{\frac s2}
	\partial_t\D_0(t+\vartheta h,\lambda)
	\]
	for some $\vartheta=\vartheta(t,h,\lambda)\in(0,1)$. Moreover,   By Lemma \ref{lem:pointwise}, the right-hand side can bound as 
	\[
	|\lambda^{\frac s2}
	\partial_t\D_0(t+\vartheta h,\lambda)|\leq C(1+\lambda)^{\frac s2}.
	\]
	Since
	\[
	\int_{\sigma(A)}(1+\lambda)^s\,
	d\|E_A(\lambda)f\|_{L^2}^2
	=
	\|f\|_{H^s(A)}^2
	<\infty,
	\]
	the dominated convergence theorem shows that the difference quotients converge in $L^2(X)$. Therefore,
	\[
	\partial_t^kA^{\frac s2}\D_0(t,A)f
	=
	\int_{\sigma(A)}
	\lambda^{\frac s2}\partial_t^k\D_0(t,\lambda)\,
	dE_A(\lambda)f,
	\qquad k=0,1.
	\]

	Since $ \one_{\sigma_L}+\one_{\sigma_M}+\one_{\sigma_H}=1 $	on $\sigma(A)$, we decompose
	\[
	\partial_t^kA^{\frac s2}\D_0(t,A)f
	=
	\sum_{i\in\{L,M,H\}}m_i(t,A)f,
	\]
	where $ 
	m_i(t,\lambda)
	:=
	\one_{\sigma_i}(\lambda)
	\lambda^{\frac s2}
	\partial_t^k\D_0(t,\lambda).$ Now we will estimate the low, middle, and high-frequency terms separately.

	For the low-frequency part, Lemma \ref{lem:pointwise} (i), together with $\lambda^{1+\frac s2}\le1$ for $\lambda\le\frac12$, gives
	\[
	\begin{aligned}
	|m_L(t,\lambda)|
	&\le
	2\left(
	\lambda^{k+\frac s2}e^{-t\lambda}
	+\lambda^{1+\frac s2}e^{-t}
	\right)\\
	&\le
	2\left(
	\lambda^{k+\frac s2}e^{-t\lambda}
	+e^{-t}
	\right).
	\end{aligned}
	\]
	Applying Lemma \ref{lem:lowmid} (i) with $ 
	\gamma=k+\frac s2,$ $ c=1,$ and $ C_0=2,
$  we obtain
\begin{align}\label{L1}
    \|m_L(t,A)f\|_{L^2}
	\lesssim
	\jb{t}^{-\gamma_q-k-\frac s2}
	\|f\|_{L^q}.
\end{align}
 For the middle-frequency part, Lemma \ref{lem:pointwise} (ii) and the inequality $\lambda^{\frac s2}\le3^{\frac s2}$ yield
	\[
	|m_M(t,\lambda)|
	\le
	7\cdot3^{\frac s2}(1+t)e^{-\frac t2}.
	\]
	Hence, by Lemma \ref{lem:lowmid} (ii) and the fact that exponential decay dominates polynomial decay, we get 
	\begin{align}\label{M1}
	\|m_M(t,A)f\|_{L^2}
	\lesssim
	e^{-\frac t4}\|f\|_{L^q}
	\lesssim
	\jb{t}^{-\gamma_q-k-\frac s2}
	\|f\|_{L^q},
\end{align}
 Finally, for the high-frequency part, Lemma \ref{lem:pointwise} (iii) gives $ 
	|\partial_t^k\D_0(t,\lambda)|
	\le3e^{-t}$ for $ \lambda>3.
$ 	By the spectral theorem
	\[
	\begin{aligned}
	\|m_H(t,A)f\|_{L^2}^2
	&=
	\int_{(3,\infty)}
	\lambda^s
	|\partial_t^k\D_0(t,\lambda)|^2\,
	d\|E_A(\lambda)f\|_{L^2}^2\\
	&\le
	9e^{-2t}
	\int_{(3,\infty)}
	(1+\lambda)^s\,
	d\|E_A(\lambda)f\|_{L^2}^2 \le
	9e^{-2t}\|f\|_{H^s(A)}^2.
	\end{aligned}
	\]
	Therefore, \begin{align}\label{H1}
	\|m_H(t,A)f\|_{L^2}
	\lesssim
	e^{-t}\|f\|_{H^s(A)}.
	\end{align}
Thus, combining the estimates \eqref{L1}, \eqref{M1}, and \eqref{H1}, we get our required estimate \eqref{K0}.
\end{proof}

\begin{prop}\label{D_1 estimate}
	Suppose that Assumption \ref{assum:A} holds. Let $q\in[1,2]$, $s\ge0$, and $k\in\{0,1\}$. Then
	\begin{equation}\label{K1}
		\|\partial_t^k A^{\frac{s}{2}}\D_1(t,A)f\|_{L^2}
		\lesssim
		\jb{t}^{-\gamma_q-k-\frac{s}{2}}\|f\|_{L^q}
		+e^{-t}\|f\|_{H^{s+2k-2}(A)}
	\end{equation}
	for all $t\ge0$ and $ 
	f\in L^q(X)\cap H^{\max\{s+2k-2,0\}}(A).$ 
	In particular, if $(k,s)\in\{(0,0),(0,1),(1,0)\}$, then
	\begin{align}\label{K1-L2}
		&\|\partial_t^k A^{\frac{s}{2}}\D_1(t,A)f\|_{L^2}
		\lesssim
		\jb{t}^{-\gamma_q-k-\frac{s}{2}}\|f\|_{L^q}
		+e^{-t}\|f\|_{L^2},\\\nonumber
		&\|\partial_t^k A^{\frac{s}{2}}\D_1(t,A)\|_{L^2\to L^2}
		\lesssim
		\jb{t}^{-k-\frac{s}{2}}.
 	\end{align}
\end{prop}

\begin{proof}
	The proof follows the same frequency decomposition as in Proposition \ref{prop:D0}. By Lemma \ref{lem:pointwise}, we can write 
	\[
	\lambda^{\frac s2}
	|\partial_t^k\D_1(t,\lambda)|
	\le
	C(1+\lambda)^{\frac12\max\{s+2k-2,0\}}
	\]
	for all $t,\lambda\ge0$. Hence, for $ 
	f\in H^{\max\{s+2k-2,0\}}(A),
 $ similar to the previous case, differentiation under the spectral integral gives
	\[
	\partial_t^kA^{\frac s2}\D_1(t,A)f
	=
	\sum_{i\in\{L,M,H\}}m_i(t,A)f,
	\]
	where $ 
	m_i(t,\lambda)
	:=
	\one_{\sigma_i}(\lambda)
	\lambda^{\frac s2}
	\partial_t^k\D_1(t,\lambda).$  For the low-frequency part, Lemma \ref{lem:pointwise} (i) gives
	\[
	\begin{aligned}
	|m_L(t,\lambda)|
	&\le
	2\left(
	\lambda^{k+\frac s2}e^{-t\lambda}
	+\lambda^{\frac s2}e^{-t}
	\right)
	\le
	2\left(
	\lambda^{k+\frac s2}e^{-t\lambda}
	+e^{-t}
	\right),
	\end{aligned}
	\]
	since $\lambda\in[0,\frac12]$ and $s\ge0$. Thuds applying Lemma \ref{lem:lowmid} (i) with $ 
	\gamma=k+\frac s2,$ $ c=1,$ and $ C_0=2
$, we have  
	\[
	\|m_L(t,A)f\|_{L^2}
	\lesssim
	\jb{t}^{-\gamma_q-k-\frac s2}\|f\|_{L^q}.
	\]

	For the middle-frequency part, Lemma \ref{lem:pointwise} (ii) and $\lambda^{\frac s2}\le3^{\frac s2}$ imply that
	\[
	|m_M(t,\lambda)|
	\le
	7\cdot3^{\frac s2}(1+t)e^{-\frac t2}.
	\]
	Thus by   Lemma \ref{lem:lowmid} (ii), we obtain
	\[
	\|m_M(t,A)f\|_{L^2}
	\lesssim
	e^{-\frac t4}\|f\|_{L^q}
	\lesssim
	\jb{t}^{-\gamma_q-k-\frac s2}\|f\|_{L^q}.
	\]

	For the high-frequency part, by Lemma \ref{lem:pointwise} (iii), we have
	\[
	\lambda^{\frac s2}
	|\partial_t^k\D_1(t,\lambda)|
	\le
	3\lambda^{\frac s2+k-1}e^{-t},
	\qquad \lambda>3.
	\]
	For $k=1$,  using the fact that $ 
	|\partial_t\D_1(t,\lambda)|
	\le2e^{-t}
	\le3\lambda^{k-1}e^{-t}.
$ 
	Let $ 	a:=s+2k-2.$  If $a<0$,   using the following identity    
	\[
	\lambda^a
	=
	(1+\lambda)^a
	\left(\frac{1+\lambda}{\lambda}\right)^{-a}
	\le
	\left(\frac43\right)^{|a|}
	(1+\lambda)^a,
	\]
	it follows from the spectral theorem that
	\[
	\begin{aligned}
	\|m_H(t,A)f\|_{L^2}^2
	&\le
	9e^{-2t}
	\int_{(3,\infty)}
	\lambda^a\,
	d\|E_A(\lambda)f\|_{L^2}^2\\
	&\lesssim
	e^{-2t}
	\int_{\sigma(A)}
	(1+\lambda)^a\,
	d\|E_A(\lambda)f\|_{L^2}^2=
	e^{-2t}\|f\|_{H^a(A)}^2.
	\end{aligned}
	\]
	Thus combining the low, middle, and high frequency estimates, we have   \eqref{K1}. Now uppose that
	\[
	(k,s)\in\{(0,0),(0,1),(1,0)\}.
	\]
	Then $a=s+2k-2\le0$, and by the Sobolev embedding $ 
	\|f\|_{H^a(A)}\le\|f\|_{L^2}.$ 
	Thus, \eqref{K1} gives the first estimate in \eqref{K1-L2}. Taking $q=2$, so that $\gamma_2=0$, and using $ 
	e^{-t}\lesssim\jb{t}^{-k-\frac s2},
$ 
	we further obtain
	\[
	\|\partial_t^kA^{\frac s2}\D_1(t,A)f\|_{L^2}
	\lesssim
	\jb{t}^{-k-\frac s2}\|f\|_{L^2},
	\]
	and this proves the second estimate in \eqref{K1-L2}.
\end{proof}
\begin{prop}[Approximation by the heat semigroup]\label{prop:diffusion}
	Suppose that Assumption \ref{assum:A} holds. Let $q\in[1,2]$, $s\ge0$, and $k\in\{0,1\}$. Then, for $i=0,1$,
	\begin{equation}\label{diffusion}
		\|\partial_t^k A^{\frac{s}{2}}
		\left(\D_i(t,A)-e^{-tA}\right)f\|_{L^2}
		\lesssim
		\jb{t}^{-\gamma_q-k-1-\frac{s}{2}}\|f\|_{L^q}
		+e^{-t}\|f\|_{H^{s+2k}(A)}
	\end{equation}
	for all $t\ge0$ and $f\in L^q(X)\cap H^{s+2k}(A)$,  where $ 
\gamma_q=2\beta\left(\frac1q-\frac12\right).
$ 
\end{prop}

\begin{proof}
	We first consider the case $i=0$. By the third identity in \eqref{identities}, we have
	\[
	\D_0(t,A)-e^{-tA}=A\D_1(t,A).
	\]
	Therefore,
	\[
	\partial_t^kA^{\frac s2}
	\left(\D_0(t,A)-e^{-tA}\right)f
	=
	\partial_t^kA^{\frac{s+2}{2}}\D_1(t,A)f.
	\]
	Applying \eqref{K1} with $s$ replaced by $s+2$, we obtain
	\[
	\begin{aligned}
	  \|\partial_t^kA^{\frac s2}
	\left(\D_0(t,A)-e^{-tA}\right)f\|_{L^2}&=\|\partial_t^kA^{\frac{s+2}{2}}\D_1(t,A)f\|_{L^2}\\
	&\lesssim
	\jb{t}^{-\gamma_q-k-1-\frac s2}\|f\|_{L^q}
	+e^{-t}\|f\|_{H^{s+2k}(A)}.
	\end{aligned}
	\]
	This proves \eqref{diffusion} for $i=0$. Now for the case $i=1$,  we let
 $ 
	F(t,\lambda):=\D_1(t,\lambda)-e^{-t\lambda}.
$  For $\lambda\ne1$, a direct computation gives
	\[
	F(t,\lambda)
	= 
	\frac{\lambda e^{-t\lambda}-e^{-t}}{1-\lambda}\quad \text{and}\quad 
	\partial_t F(t,\lambda)
	=
	\frac{e^{-t}-\lambda^2e^{-t\lambda}}{1-\lambda}.
	\]
	As in the proofs of Propositions \ref{prop:D0} and \ref{D_1 estimate}, we decompose
	\[
	\partial_t^kA^{\frac s2}
	\left(\D_1(t,A)-e^{-tA}\right)f
	=
	\sum_{j\in\{L,M,H\}}m_j(t,A)f,
	\]
	where $ 
	m_j(t,\lambda)
	:=
	\one_{\sigma_j}(\lambda)
	\lambda^{\frac s2}\partial_t^k F(t,\lambda).$

	Now for the low-frequency part $\lambda\in[0,\frac12]$, since $(1-\lambda)^{-1}\le2$, we have
	\[
	\lambda^{\frac s2}
	|\partial_t^k F(t,\lambda)|
	\le
	2\left(
	\lambda^{k+1+\frac s2}e^{-t\lambda}
	+\lambda^{\frac s2}e^{-t}
	\right).
	\]
	Using $\lambda^{\frac s2}\le1$, we obtain
	\[
	|m_L(t,\lambda)|
	\le
	2\left(
	\lambda^{k+1+\frac s2}e^{-t\lambda}
	+e^{-t}
	\right).
	\]
	Now applying Lemma \ref{lem:lowmid} (i)  with
$ 
	\gamma=k+1+\frac s2, c=1,$ and $ C_0=2,
$ we have
	\[
	\|m_L(t,A)f\|_{L^2}
	\lesssim
	\jb{t}^{-\gamma_q-k-1-\frac s2}\|f\|_{L^q}.
	\]
 For the middle-frequency part, let $\lambda\in(\frac12,3]$. By Lemma \ref{lem:pointwise} (ii), we have
	\[
	|\partial_t^k\D_1(t,\lambda)|
	\le
	7(1+t)e^{-\frac t2}.
	\]
	Moreover, $ 
	\lambda^ke^{-t\lambda}
	\le
	3e^{-\frac t2},
	$ $ k\in\{0,1\}.
	$ 
	Since $\lambda^{\frac s2}\le3^{\frac s2}$, it follows that
	\[
	\begin{aligned}
	|m_M(t,\lambda)|
	&\le
	\lambda^{\frac s2}
	\left(
	|\partial_t^k\D_1(t,\lambda)|
	+\lambda^ke^{-t\lambda}
	\right)\\
	&\le
	3^{\frac s2}
	\big(7(1+t)+3\big)e^{-\frac t2}.
	\end{aligned}
	\]
	Therefore, Lemma \ref{lem:lowmid} (ii) gives
	\[
	\|m_M(t,A)f\|_{L^2}
	\lesssim
	e^{-\frac t4}\|f\|_{L^q}
	\lesssim
	\jb{t}^{-\gamma_q-k-1-\frac s2}\|f\|_{L^q}.
	\]

	Finally, for $\lambda>3$, applying Lemma \ref{lem:pointwise} (iii) together with $e^{-t\lambda}\le e^{-3t}$, we have
	\[
	\begin{aligned}
	\lambda^{\frac s2}
	|\partial_t^k F(t,\lambda)|
	&\le
	\lambda^{\frac s2}
	\left(
	|\partial_t^k\D_1(t,\lambda)|
	+\lambda^ke^{-t\lambda}
	\right)\\
	&\le
	\lambda^{\frac s2}
	\left(
	3e^{-t}+\lambda^ke^{-3t}
	\right)\\
	&\le
	4\lambda^{\frac s2+k}e^{-t} \le
	4(1+\lambda)^{\frac{s+2k}{2}}e^{-t}.
	\end{aligned}
	\]
	By the spectral theorem, we have
	\[
	\begin{aligned}
	\|m_H(t,A)f\|_{L^2}^2
	&\le
	16e^{-2t}
	\int_{(3,\infty)}
	(1+\lambda)^{s+2k}\,
	d\|E_A(\lambda)f\|_{L^2}^2\le
	16e^{-2t}\|f\|_{H^{s+2k}(A)}^2.
	\end{aligned}
	\]
	Therefore,
	\[
	\|m_H(t,A)f\|_{L^2}
	\lesssim
	e^{-t}\|f\|_{H^{s+2k}(A)}.
	\]
Combining the low, middle, and high-frequency estimates proves \eqref{diffusion} for $i=1$, and  completes the proof of the proposition.   
\end{proof}

For the nonlinear diffusion phenomenon, we also require a version of \eqref{diffusion} that is valid away from $t=0$ and does not involve any loss of regularity at high frequencies.

\begin{lem}\label{lem:diffusion-away}
	Suppose that Assumption \ref{assum:A} holds. Let $r\in[1,2]$, let $ 
	(k,s)\in\{(0,0),(0,1),(1,0)\},
$  and set $ 
	\ell:=k+\frac s2. $ 	Then, for all $t\ge\frac12$,
	\begin{align*}
		\|\partial_t^k A^{\frac{s}{2}}
		(\D_0(t,A)-e^{-tA})f\|_{L^2}
		&\lesssim
		\jb{t}^{-\gamma_r-\ell-1}\|f\|_{L^r}
		+e^{-t}\|f\|_{H^1(A)},\\
		\|\partial_t^k A^{\frac{s}{2}}
		(\D_1(t,A)-e^{-tA})g\|_{L^2}
		&\lesssim
		\jb{t}^{-\gamma_r-\ell-1}\|g\|_{L^r}
		+e^{-t}\|g\|_{L^2}
	\end{align*}
	for $f\in L^r(X)\cap H^1(A)$ and $g\in L^r(X)\cap L^2(X)$, where $ 
\gamma_r=2\beta\left(\frac1r-\frac12\right).
$ 
\end{lem}

\begin{proof}
	As before, we decompose the operators into their low, middle, and high-frequency parts.	For $\D_0(t,A)-e^{-tA}$, by \eqref{identities}, its corresponding multiplier is given by 
	\[
	\lambda^{\frac s2}
	\partial_t^k\big(\D_0(t,\lambda)-e^{-t\lambda}\big)
	=
	\lambda^{\frac s2+1}\partial_t^k\D_1(t,\lambda).
	\]
	For $\lambda\in[0,\frac12]$, Lemma \ref{lem:pointwise} (i) gives
	\[
	\lambda^{\frac s2+1}
	|\partial_t^k\D_1(t,\lambda)|
	\le
	2\left(
	\lambda^{\ell+1}e^{-t\lambda}
	+\lambda^{\frac s2+1}e^{-t}
	\right)
	\le
	2\left(
	\lambda^{\ell+1}e^{-t\lambda}
	+e^{-t}
	\right)
	\] with $\ell:=k+\frac s2$. 	For $\lambda\in(\frac12,3]$, Lemma \ref{lem:pointwise} (ii) yields
	\[
	\lambda^{\frac s2+1}
	|\partial_t^k\D_1(t,\lambda)|
	\le
	7\cdot3^{\frac s2+1}(1+t)e^{-\frac t2}.
	\]
	Therefore, Lemma \ref{lem:lowmid}, applied with $\gamma=\ell+1$, shows that the low and middle-frequency parts satisfy
	\[
	\|\partial_t^k A^{\frac{s}{2}}
	(\D_0(t,A)-e^{-tA})f\|_{L^2}
	\lesssim
	\jb{t}^{-\gamma_r-\ell-1}\|f\|_{L^r},
	\]where $ 
\gamma_r=2\beta\left(\frac1r-\frac12\right).
$  For $\D_1(t,A)-e^{-tA}$, the required low and middle-frequency estimates were established in the proof of Proposition \ref{prop:diffusion}. These estimates hold for all $t\ge0$ and give
	\[
	\|\partial_t^k A^{\frac{s}{2}}
	(\D_1(t,A)-e^{-tA})g\|_{L^2}
	\lesssim
	\jb{t}^{-\gamma_r-\ell-1}\|g\|_{L^r}
	\]
	on the low and middle-frequency regions.

	For the  high-frequency estimate, let $\lambda>3$ and $t\ge\frac12$. Since $ 
	(k,s)\in\{(0,0),(0,1),(1,0)\},$ 
	we have $\ell\le1$ and $\frac s2\le\frac12$. By Lemma \ref{lem:pointwise} (iii), we have
	\[
	\lambda^{\frac s2}
	|\partial_t^k\D_0(t,\lambda)|
	\le
	3\lambda^{\frac s2}e^{-t}
	\le
	3(1+\lambda)^{\frac12}e^{-t},
	\]
	and
	\[
	\lambda^{\frac s2}
	|\partial_t^k\D_1(t,\lambda)|
	\le
	3\lambda^{\ell-1}e^{-t}
	\le
	3e^{-t}.
	\]

	For the heat multiplier, for $\lambda\ge3$ and $t\ge\frac12$, we have
	\[
	t\lambda-\frac{3t}{2}-\frac{\lambda}{4}
	=
	t\left(\lambda-\frac32\right)-\frac{\lambda}{4}
	\ge
	\frac12\left(\lambda-\frac32\right)-\frac{\lambda}{4}
	=
	\frac{\lambda-3}{4}
	\ge0.
	\]
	Hence,
	\[
	\begin{aligned}
	\lambda^{\frac s2}
	|\partial_t^ke^{-t\lambda}|
	&=
	\lambda^\ell e^{-t\lambda}\le
	\lambda e^{-t\lambda}\le
	\lambda e^{-\frac{\lambda}{4}}e^{-\frac{3t}{2}}\le
	\frac4e\,e^{-t}.
	\end{aligned}
	\]
	Combining these two, for the high-frequency region, the multiplier associated with $ 
	\partial_t^kA^{\frac s2}
	(\D_0(t,A)-e^{-tA})
$ 	is bounded by $C(1+\lambda)^{\frac12}e^{-t},$
	while the multiplier associated with $ 
	\partial_t^kA^{\frac s2}
	(\D_1(t,A)-e^{-tA}) $ 
	is bounded by $Ce^{-t}.$
 Thus 	the spectral theorem therefore gives
	\[
	\|\partial_t^kA^{\frac s2}
	(\D_0(t,A)-e^{-tA})f\|_{L^2}
	\lesssim
	e^{-t}\|f\|_{H^1(A)}
	\]
	and
	\[
	\|\partial_t^kA^{\frac s2}
	(\D_1(t,A)-e^{-tA})g\|_{L^2}
	\lesssim
	e^{-t}\|g\|_{L^2}
	\]
	for the corresponding high-frequency parts. 	Combining the low, middle, and high-frequency estimates completes the proof.
\end{proof}

\begin{proof}[Proof of Theorem \ref{thm:linear}]
	By the representation formula \eqref{eq:formula} of the solution to \eqref{Linear} and the triangle inequality, we can write
	\[
	\begin{aligned}
	\|\partial_t^kA^{\frac s2}u_A(t)\|_{L^2}
	&\le
	\|\partial_t^kA^{\frac s2}\D_0(t,A)u_0\|_{L^2}+
	\|\partial_t^kA^{\frac s2}\D_1(t,A)u_1\|_{L^2}.
	\end{aligned}
	\]
	Applying \eqref{K0} with $f=u_0$ and \eqref{K1} with $f=u_1$, we get 
    \begin{align*}
        \|\partial_t^kA^{\frac s2}u_A(t)\|_{L^2}
	&\le  
		\jb{t}^{-\gamma_q-k-\frac{s}{2}}\|u_0\|_{L^q}
		+e^{-t}\|u_0\|_{H^s(A)}+\jb{t}^{-\gamma_q-k-\frac{s}{2}}\|u_1\|_{L^q}
		+e^{-t}\|u_1\|_{H^{s+2k-2}(A)}\\
        &= \jb{t}^{-\gamma_q-k-\frac{s}{2}}\left ( \|u_0\|_{L^q}+ \|u_1\|_{L^q} \right)  + e^{-t}\left(\|u_0\|_{H^{s}(A)} + \|u_1\|_{H^{s+2k-2}(A)}\right)
 \end{align*}
  where $ 
\gamma_q=2\beta\left(\frac1q-\frac12\right).
$  Again, since
	\[
	\begin{aligned}
	u_A(t)-e^{-tA}(u_0+u_1)
	&=
	\big(\D_0(t,A)-e^{-tA}\big)u_0+
	\big(\D_1(t,A)-e^{-tA}\big)u_1.
	\end{aligned}
	\]
	Applying \eqref{diffusion} to the first term with $i=0$ and $f=u_0$, and to the second term with $i=1$ and $f=u_1$, gives \eqref{lin-diffusion}
    
 \end{proof}

\section{Local well-posedness}\label{sec:local}
This section is devoted to studying the local well-posedness of the the Cauchy problem for the semilinear wave equation  with  viscoelastic damping \eqref{ndw}. For $T>0$, we recall the space $Z(T)$, defined in Section 1 with the norm
\[
\|u\|_{Z(T)}:=\sup_{0\le t\le T}\big(\|u(t)\|_{H^1(A)}+\|\partial_tu(t)\|_{L^2}\big).
\]  
Also, a function $u\in Z(T)$ is said to be a \emph{mild solution} of \eqref{ndw} on $[0,T]$ if it satisfies
\begin{equation}\label{mild}
	u(t)=\D_0(t,A)u_0+\D_1(t,A)u_1
	+\int_0^t\D_1(t-\tau,A)F(u(\tau))\,d\tau,
	\qquad t\in[0,T].
\end{equation}

\begin{prop} \label{prop:local}
	Suppose that $A$ satisfies Assumptions \ref{assum:A} and \ref{assum:B}. Let $p\in(1,\infty)$ satisfy \eqref{additional-assum}, and let $(u_0,u_1)\in H^1(A)\times L^2(X)$. Then there exists a time $T>0$, depending only on $\|u_0\|_{H^1(A)}+\|u_1\|_{L^2}$, such that \eqref{ndw} admits a unique mild solution $u\in Z(T)$.

	Moreover, if the maximal existence time $T_{\max}$ is finite, then
	\[
	\lim_{t\to T_{\max}}
	\left(
	\|u(t)\|_{H^1(A)}+\|\partial_tu(t)\|_{L^2}
	\right)=\infty,
	\]
	where
	\[
	T_{\max}=T_{\max}(u_0,u_1):=
	\sup\left\{
	T>0:
	\text{\eqref{ndw} has a unique mild solution $u\in Z(T)$}
	\right\}.
	\]
\end{prop}
\begin{proof}
The proof follows from a standard contraction argument, similar to that in \cite[Proposition 2.7]{ITW-2021}. We include the details for completeness. 	We start with the linear estimates. Using the fact  $(1+\lambda)|\D_1|^2\le\big((1+\lambda)|\D_1|\big)|\D_1|\le C$ with with  Lemma \ref{lem:pointwise}, there exists $C_0\ge1$ such that $$|\D_0|+|\partial_t\D_0|+(1+\lambda)^{\frac12}|\D_1|+|\partial_t\D_1|\le C_0/2$$ for all $t,\lambda\ge0$. Then   from the spectral theorem that, for $t\ge0$,  we get $$\|\D_0(t,A)f\|_{H^1(A)}^2=\int|\D_0(t,\lambda)|^2(1+\lambda)\,d\|E_A(\lambda)f\|_{L^2}^2\le\frac{C_0^2}4\|f\|_{H^1(A)}^2,$$ whereas $$\|\D_1(t,A)g\|_{H^1(A)}^2=\int(1+\lambda)|\D_1(t,\lambda)|^2\,d\|E_A(\lambda)g\|_{L^2}^2\le\frac{C_0^2}4\|g\|_{L^2}^2,$$
consequently
	\begin{equation}\label{L2bounds}
		\begin{gathered}\vspace{0.2cm}
		\|\D_0(t,A)f\|_{H^1(A)}+\|\partial_t\D_0(t,A)f\|_{L^2}\le C_0\|f\|_{H^1(A)}\\ 
		\|\D_1(t,A)g\|_{H^1(A)}+\|\partial_t\D_1(t,A)g\|_{L^2}\le C_0\|g\|_{L^2}.
		\end{gathered}
	\end{equation}
Now using  H\"older's inequality  along with  \eqref{additional-assum} and Lemma \ref{lem:embedding} (applied with $r=2p$), we get 
	\begin{equation}\label{F-Lip}
		\begin{split}
		\|F(u)-F(v)\|_{L^2}&\le C\big\|(|u|+|v|)^{p-1}|u-v|\big\|_{L^2}\\&\le C\big(\|u\|_{L^{2p}}+\|v\|_{L^{2p}}\big)^{p-1}\|u-v\|_{L^{2p}}\\
		&\le C_1\big(\|u\|_{H^1(A)}+\|v\|_{H^1(A)}\big)^{p-1}\|u-v\|_{H^1(A)}
		\end{split}
	\end{equation}
	for $u,v\in H^1(A)$.  In particular, taking $v=0$ and using $F(0)=0$, we obtain $F(u)\in L^2(X)$. Furthermore, applying \eqref{F-Lip} to $u(t)$ and $u(t_0)$ shows that $F(u)\in C([0,T];L^2(X))$ whenever $u\in C([0,T];H^1(A))$.

		For the Duhamel term, we let $\psi\in C([0,T];L^2(X))$ and define
	\[
	N(t):=\int_0^t\D_1(t-\tau,A)\psi(\tau)\,d\tau,
	\]
	where the integral is understood as a Bochner integral in $L^2(X)$. By \eqref{L2bounds}, we 
	\begin{align}\label{K1}
	\|N(t)\|_{H^1(A)}
	\le \int_0^t\|\D_1(t-\tau,A)\psi(\tau)\|_{H^1(A)}\,d\tau\leq C_0t\sup_{0\le\tau\le T}\|\psi(\tau)\|_{L^2}.
	\end{align}
 
	We compute $\partial_tN$ using the Leibniz rule for $L^2(X)$-valued integrals.
%
	Since $\D_1(0,A)=0$, the Leibniz rule yields
	\[
	\begin{aligned}
		\partial_tN(t)
		&=\D_1(0,A)\psi(t)
		+\int_0^t \partial_t\D_1(t-\tau,A)\psi(\tau)\,d\tau\\
		&=\int_0^t \partial_t\D_1(t-\tau,A)\psi(\tau)\,d\tau.
	\end{aligned}
	\]
	Thus by  \eqref{L2bounds}, we get
	\begin{align}\label{K2}
		\|\partial_tN(t)\|_{L^2}
		&\le \int_0^t
		\|\partial_t\D_1(t-\tau,A)\psi(\tau)\|_{L^2}\,d\tau
		\notag\\
		&\le C_0\int_0^t\|\psi(\tau)\|_{L^2}\,d\tau
		\le C_0t\sup_{0\le\tau\le T}\|\psi(\tau)\|_{L^2}.
	\end{align}
 Consequently, by \eqref{K1} and  \eqref{K2}, we have
	$N\in Z(T)$ and
	\[
	\|N\|_{Z(T)}
	\le 2C_0T\sup_{0\le\tau\le T}\|\psi(\tau)\|_{L^2}.
	\]
 	Set $M:=\|u_0\|_{H^1(A)}+\|u_1\|_{L^2}$ and $R:=4C_0M$, and let $\Phi(u)$ denote the right-hand side of \eqref{mild}. Since $
	B_R:=\{u\in Z(T):\|u\|_{Z(T)}\le R\}
	$ 
	is a closed subset of the Banach space $Z(T)$, it is a complete metric. By \eqref{L2bounds}, the $Z(T)$-norm of the linear part of $\Phi(u)$ is at most $C_0M\le\frac R4$. Combining \eqref{F-Lip} with $v=0$ and the estimate for $N$ with $\psi=F(u)$, for $u,v\in B_R$, we obtain
$$
	\|\Phi(u)\|_{Z(T)}\le \frac R4+2C_0C_1T(2R)^{p-1}R$$ and $$
	\|\Phi(u)-\Phi(v)\|_{Z(T)}\le 2C_0C_1T(2R)^{p-1}\|u-v\|_{Z(T)}.
$$
	If $T>0$ is chosen so that $2C_0C_1T(2R)^{p-1}\le\frac12$, then $\Phi$ maps $B_R$ into itself and is a contraction on $B_R$. The Banach fixed point theorem therefore gives a unique fixed point $u\in B_R$, which is a mild solution of \eqref{ndw} on $[0,T]$. 
	
	Its important to note that    $T$ depends only on $M$. 	   Suppose  that $T_{\max}<\infty$ and that
	\[
\|u(t_n)\|_{H^1(A)}+\|\partial_tu(t_n)\|_{L^2}\le K
	\]
	for some $K>0$ and some sequence $t_n\to T_{\max}$. Let $T(K)>0$ be the existence time obtained above for data of size at most $K$. Choose $n$ sufficiently large so that $t_n+T(K)>T_{\max}$. Solving \eqref{ndw} from time $t_n$ with data $(u(t_n),\partial_tu(t_n))$,  we can extends $u$ to a mild solution on $[0,t_n+T(K)]$. By the uniqueness, this extension agrees with the original solution on their common interval of existence, which  is the contradiction. Therefore,
	\[
\|u(t)\|_{H^1(A)}+\|\partial_tu(t)\|_{L^2}\to\infty
	\qquad\text{as }t\to T_{\max}.
	\]
\end{proof}

\begin{rem}\label{rem:energy}
	Here we want to compare the energy space of \cite{ITW-2021} with our space      $Z(T)$, defined in Section 1.  	The energy space $H^1(A)\times L^2(X)$ and the solution class $Z(T)=C([0,T];H^1(A))\cap C^1([0,T];L^2(X))$ used in Proposition \ref{prop:local} and Theorem \ref{thm:sdge} are the same as those considered for the damped wave equation $\partial_t^2u+Au+\partial_tu=F(u)$ in \cite[Proposition 2.7 and Theorem 2.8]{ITW-2021}. The restriction \eqref{additional-assum} and the smallness quantity $I_0$ are also the same. The viscoelastic term, however, introduces additional dissipation within this space. Indeed, formally taking the inner product of \eqref{ndw} with $\partial_tu$ yields
	\[
	\frac{d}{dt}\,\frac12\Big(\|\partial_tu(t)\|_{L^2}^2+\|A^{\frac12}u(t)\|_{L^2}^2\Big)+\|\partial_tu(t)\|_{L^2}^2+\|A^{\frac12}\partial_tu(t)\|_{L^2}^2=\langle F(u(t)),\partial_tu(t)\rangle_{L^2},
	\]
	whereas the dissipation term for the damped wave equation consists only of $\|\partial_tu(t)\|_{L^2}^2$. This suggests the additional regularity $\partial_tu\in L^2(0,T;H^1(A))$. Indeed, 	in the case of    linear part for $u_1\in L^2(X)$, Lemma \ref{lem:pointwise} and \eqref{D_0} leads to 
	\[
	\int_0^\infty\|A^{\frac12}\partial_t\D_1(t,A)u_1\|_{L^2}^2\,dt=\int_{\sigma(A)}\Big(\int_0^\infty\lambda|\partial_t\D_1(t,\lambda)|^2\,dt\Big)\,d\|E_A(\lambda)u_1\|_{L^2}^2\le C\|u_1\|_{L^2}^2.
	\]

On the other hand, 	    for the damped wave equation, the high-frequency component of the solution oscillates and decays like $e^{-\frac t2}$, but without any smoothing effect. In the present setting, however, $\D_1(t,\lambda)\approx e^{-t}\lambda^{-1}$ gains two derivatives on $u_1$, while $\partial_t\D_1(t,\lambda)\approx e^{-t\lambda}$ exhibits parabolic type behavior. Accordingly, the linear $L^2$-estimates in \cite[Theorem 2.2]{ITW-2021} require $f\in H^{k+s-1}(A)$, whereas \eqref{K1} requires only $u_1\in H^{s+2k-2}(A)$. For the three quantities $u$, $A^{\frac12}u$ and $\partial_tu$ appearing in Theorem \ref{thm:sdge}, both conditions reduce to the same energy space $H^1(A)\times L^2(X)$.
\end{rem}

\section{Proofs of Theorems \ref{thm:sdge} and \ref{thm:diffusion}}\label{sec:proof}
This section is devoted to studying the global well-posedness and the diffusion phenomenon for this global solution of the Cauchy problem  \eqref{ndw}, i.e., we show that, as $t\to\infty$, the solution is asymptotically approximated by the solution of the corresponding linear or nonlinear heat equation. Throughout this section, we assume that $q\in[1,2]$ and $p\in(1,\infty)$ satisfy \eqref{supercritical} and \eqref{additional-assum}, i.e.,  
\begin{equation*}
	p>1+\frac{1}{2\beta},\quad
	\frac{2}{p}<2\beta(p-1),
	\quad
	q\in\left[
	\max\left\{1,\frac{2}{p}\right\},
	\min\{2,2\beta(p-1)\}
	\right],
\end{equation*}
together with  
\begin{equation}\label{additional-assum}
	p\le\frac{2\beta}{2\beta-1}
	\quad\text{if }\beta>\frac12.
\end{equation}
We set
\[
\kappa := \max\left\{1,\frac2p\right\},\qquad
\rho:=\frac{2\beta(p-1)}{q}\ \ (\ge1),\qquad
\delta=
\begin{cases}
	0\quad &\text{if } q < 2\beta (p-1),\\
	1 & \text{if } q = 2\beta (p-1).
\end{cases}
\]
Then it follows from  that $\kappa\le q$. Now  for $T>0$ and $\phi\in Z(T)$, we define
\begin{equation}\label{def:X}
	\|\phi\|_{X(T)} :=
	\sup_{0<t< T}
	\Big\{
	\jb{t}^{\gamma_q}
	\|\phi(t)\|_{L^2}
	+ \jb{t}^{\gamma_q + \frac12}
	\|A^\frac12 \phi(t)\|_{L^2}
	+  \jb{t}^{\gamma_q + 1}
	(\log(2+t))^{-\delta} \|\partial_t \phi(t)\|_{L^2}
	\Big\},
\end{equation}
where $ \gamma_q=2\beta\left(\frac1q-\frac12\right).$
\begin{lem} \label{lem:interpolation}
	Let $r\in [2,\infty]$ satisfy $\beta (\frac12 - \frac1r) \le \frac14$
	and $(r,\beta) \ne (\infty,\frac12)$. Then
	\[
	\sup_{0<t<T}
	\jb{t}^{2\beta (\frac{1}{q} - \frac{1}{r})}\|\phi(t)\|_{L^r}
	\lesssim \|\phi\|_{X(T)},
	\]
	where the implicit constant is independent of $T$.
\end{lem}

	\begin{proof}
	The argument follows that of \cite{ITW-2021} and uses only the first two terms in \eqref{def:X}, which agree with the corresponding terms in the norm considered there.  Then by the definition of the norm in \eqref{def:X}, we get
	\[
	\|\phi(t)\|_{L^2}\le\jb{t}^{-\gamma_q}\|\phi\|_{X(T)}\quad \text{and} \quad \|A^{\frac12}\phi(t)\|_{L^2}\le\jb{t}^{-\gamma_q-\frac12}\|\phi\|_{X(T)}.
	\]
 where  $\theta:=4\beta(\frac12-\frac1r)\in[0,1]$.    Again 	for $\theta<1$, Lemma \ref{lem:GN} yields
	\begin{align*}
			\|\phi(t)\|_{L^r}\le &C\|\phi(t)\|_{L^2}^{1-\theta}\|A^{\frac12}\phi(t)\|_{L^2}^{\theta}\\&\le C\jb{t}^{-\gamma_q(1-\theta)-(\gamma_q+\frac12)\theta}\|\phi\|_{X(T)}\\&=C\jb{t}^{-\gamma_q-\frac\theta2}\|\phi\|_{X(T)},
	\end{align*}
 where  $\gamma_q+\frac\theta2=2\beta(\frac1q-\frac12)+2\beta(\frac12-\frac1r)=2\beta(\frac1q-\frac1r).$  	If $\theta=1$, then, as in the proof of Lemma \ref{lem:embedding}, we have $\beta>\frac12$, $r=\frac{4\beta}{2\beta-1}$ and by Lemma \ref{lem:cS}, we get
	\[
	\|\phi(t)\|_{L^r}\le C\|A^{\frac12}\phi(t)\|_{L^2}\le C\jb{t}^{-\gamma_q-\frac12}\|\phi\|_{X(T)},
	\]
	where $ 
	\gamma_q+\frac12=2\beta(\frac1q-\frac1r)$ (since $2\beta(\frac12-\frac1r)=\frac12$).  Notice that in both cases, the constant $C$ depends only on the constants appearing in Lemmas \ref{lem:GN} and \ref{lem:cS}, and is independent of $T$. Finally, taking the supremum over $t\in(0,T)$, we completes the proof.
\end{proof}

	To estimate the Duhamel term, we introduce another norm
	\[
	\|\psi\|_{Y(T)} :=
	\sup_{0<t<T}
	\left\{
	\jb{t}^{2\beta ( \frac{1}{q} - \frac{1}{2p})p}
	\|\psi(t)\|_{L^2} +
	\jb{t}^{2\beta ( \frac{1}{q} - \frac{1}{\kappa p})p}
	\|\psi(t)\|_{L^\kappa}
	\right\}.
	\]
	For simplicity, we set $b_2:=2\beta ( \frac{1}{q} - \frac{1}{2p})p$, $b_\kappa:=2\beta ( \frac{1}{q} - \frac{1}{\kappa p})p$, and $d:=\gamma_\kappa-\gamma_q = 2\beta(\frac1\kappa-\frac1q)\ge0$.  
	For $\rho:=\frac{2\beta(p-1)}{q}$, these exponents satisfy
	\[
	b_2=2\beta(\frac pq-\frac12)
	=2\beta(\frac1q-\frac12)+\frac{2\beta(p-1)}{q}
	=\gamma_q+\rho,
	\]
	and
	\[
	b_\kappa=2\beta(\frac pq-\frac1\kappa)
	=\frac{2\beta(p-1)}{q}-2\beta(\frac1\kappa-\frac1q)
	=\rho-d.
	\]

\begin{lem}\label{lem:keyest1}
	Let $\psi\in C([0,T];L^2(X))$ with $\|\psi\|_{Y(T)}<\infty$. Then
	\[
	\left\|
	\int_0^t \D_1(t - \tau, A) \psi(\tau)\, d\tau
	\right\|_{X(T)}
	\lesssim \|\psi\|_{Y(T)},
	\]
	where the implicit constant does not depend on $T$.
\end{lem}

\begin{proof}
		Let $
	N(t)=\displaystyle \int_0^t \D_1(t - \tau, A) \psi(\tau)\, d\tau.$ 
	As established in the proof of Proposition \ref{prop:local}, we have $N\in Z(T)$ and since $\D_1(0,\lambda)=0$, we also have
	\[
	\partial_tN(t)=\int_0^t\partial_t\D_1(t-\tau,A)\psi(\tau)\,d\tau.
	\]
	 Let $(k,s)\in\{(0,0),(0,1),(1,0)\}$, set $\ell:=k+\frac s2\in\{0,\frac12,1\}$, and define $\delta_\ell:=\delta$ if $\ell=1$ and $\delta_\ell:=0$ otherwise. Then by  the triangle inequality for Bochner integrals
	\[
	\|\partial_t^kA^{\frac s2}N(t)\|_{L^2}\le I_\ell(t)+II_\ell(t),
	\]
	where
$$
	I_\ell(t):=\int_0^{\frac t2}\|\partial_t^kA^{\frac s2}\D_1(t-\tau,A)\psi(\tau)\|_{L^2}\,d\tau$$ and$$
	II_\ell(t):=\int_{\frac t2}^t\|\partial_t^kA^{\frac s2}\D_1(t-\tau,A)\psi(\tau)\|_{L^2}\,d\tau.
	$$
	Since $\|N\|_{X(T)}$ is the supremum over $t\in(0,T)$ of the sum of the three quantities
	\[
	\jb{t}^{\gamma_q+\ell}(\log(2+t))^{-\delta_\ell}
	\|\partial_t^kA^{\frac s2}N(t)\|_{L^2},
	\]
	it is enough to prove that
	\begin{equation}\label{claim-key1}
	\jb{t}^{\gamma_q+\ell}(\log(2+t))^{-\delta_\ell}\big(I_\ell(t)+II_\ell(t)\big)\le C\|\psi\|_{Y(T)},\qquad 0<t<T,
	\end{equation}
	where $C$ is independent of $t$ and $T$.

		We first estimate $I_\ell(t)$. If $0\le\tau\le\frac t2$, then $t-\tau\ge\frac t2$, and hence $e^{-(t-\tau)}\le e^{-\frac t2}$ and $$\jb{t-\tau}^2\ge1+\frac{t^2}4\ge\frac14\jb{t}^2.$$ Applying the first estimate in \eqref{K1-L2}, with $q$ replaced by $\kappa\in[1,2]$, $s=2-2k$, and $f=\psi(\tau)\in L^\kappa(X)\cap L^2(X)$, and then using the definition of $\|\cdot\|_{Y(T)}$, we obtain
	\[
	\begin{split}
	\|\partial_t^kA^{\frac s2}\D_1(t-\tau,A)\psi(\tau)\|_{L^2}
	&\le C\jb{t-\tau}^{-\gamma_\kappa-\ell}\|\psi(\tau)\|_{L^\kappa}
	+Ce^{-(t-\tau)}\|\psi(\tau)\|_{L^2}\\
	&\le C\jb{t}^{-\gamma_\kappa-\ell}\jb{\tau}^{-b_\kappa}\|\psi\|_{Y(T)}
	+Ce^{-\frac t2}\jb{\tau}^{-b_2}\|\psi\|_{Y(T)}.
	\end{split}
	\]
	Integrating over $[0,\frac t2]$, multiplying by $\jb{t}^{\gamma_q+\ell}$, and using $\gamma_q-\gamma_\kappa=-d\leq 0$ with  $b_2\ge0$, we obtain
	\begin{align*}
	    \jb{t}^{\gamma_q+\ell}I_\ell(t)&\le C\Big(J(t)+e^{-\frac t2}\jb{t}^{\gamma_q+1}\int_0^{\frac t2}\jb{\tau}^{-b_2}\,d\tau\Big)\|\psi\|_{Y(T)}\\
        &\leq C (J(t)+ e^{-\frac t2}\jb{t}^{\gamma_q+2})
	\end{align*}
	where 
	\begin{align}\label{J}
	    J(t):=\jb{t}^{-d}\int_0^{\frac t2}\jb{\tau}^{-b_\kappa}\,d\tau.
	\end{align}
	 Now using the elementary bounds
	\begin{equation}\label{elem-int}
	\int_0^{\frac t2}\jb{\tau}^{-a}\,d\tau\le
	\begin{cases}
		C & (a>1),\\
		C\log(2+t) & (a=1),\\
		C\jb{t}^{1-a} & (a<1),
	\end{cases}
	\end{equation}
	  and  the identity $b_\kappa=\rho-d$, we get 
	\begin{equation*}
	J(t)\le C
	\begin{cases}
		C\jb{t}^{-d}  \leq C & (b_\kappa>1),\\
    C\jb{t}^{-d}\log(2+t)  \leq C & (b_\kappa=1 ~\text{and}~ d>0),\\
		C\jb{t}^{1-b_\kappa-d}  = C\jb{t}^{1-\rho}\leq C & (b_\kappa<1),
	\end{cases}
	\end{equation*}
It remains to consider the case $b_\kappa=1$ and $d=0.$ For  $d=0$ we get  $\kappa=q$. If $p\ge2$, then $\kappa=q=1$ and $\rho=2\beta(p-1)>1$ by the first condition in \eqref{supercritical}. If $p<2$, then $\kappa=q=\frac2p$ and $\rho=\beta p(p-1)>1$ by the second condition in \eqref{supercritical}. Thus, in both cases, $b_\kappa=\rho>1$ and thus $J$ is bounded. Since $(\log(2+t))^{-\delta_\ell}\le(\log2)^{-1}$, it follows that
\begin{align}\label{I_1}
    \jb{t}^{\gamma_q+\ell}(\log(2+t))^{-\delta_\ell}I_\ell(t)
	\le C\|\psi\|_{Y(T)}.
\end{align}
On the other hand, for $\frac t2\le\tau\le t$, we have $\jb{\tau}\ge\frac12\jb{t}$. The second estimate in \eqref{K1-L2}, together with the definition of $\|\cdot\|_{Y(T)}$, gives
	\[
	\|\partial_t^kA^{\frac s2}\D_1(t-\tau,A)\psi(\tau)\|_{L^2}
	\le C\jb{t-\tau}^{-\ell}\|\psi(\tau)\|_{L^2}
	\le C\jb{t-\tau}^{-\ell}\jb{t}^{-b_2}\|\psi\|_{Y(T)}.
	\]
	Integrating over $[\frac t2,t]$ and making the change of variables $\sigma=t-\tau$, we obtain
	\[
	\jb{t}^{\gamma_q+\ell}II_\ell(t)
	\le C\jb{t}^{\gamma_q+\ell-b_2}
	\int_0^{\frac t2}\jb{\sigma}^{-\ell}\,d\sigma\,
	\|\psi\|_{Y(T)}.
	\]
	If $\ell\in\{0,\frac12\}$, then \eqref{elem-int} gives
	\[
	\int_0^{\frac t2}\jb{\sigma}^{-\ell}\,d\sigma
	\le C\jb{t}^{1-\ell}.
	\]
	Therefore, using $b_2=\gamma_q+\rho$ and $\rho\ge1$, we find
	\[
	\jb{t}^{\gamma_q+\ell}II_\ell(t)
	\le C\jb{t}^{\gamma_q+1-b_2}\|\psi\|_{Y(T)}
	=C\jb{t}^{1-\rho}\|\psi\|_{Y(T)}
	\le C\|\psi\|_{Y(T)}.
	\]
	If $\ell=1$, again \eqref{elem-int} yields
	\[
	\jb{t}^{\gamma_q+1}II_1(t)
	\le C\jb{t}^{1-\rho}\log(2+t)\|\psi\|_{Y(T)}
	\]   and consequently 
    	\[
	(\log(2+t))^{-\delta} \jb{t}^{\gamma_q+1}II_1(t)
	\le C\jb{t}^{1-\rho}(\log(2+t))^{1-\delta} \|\psi\|_{Y(T)}
	\]
	If $q<2\beta(p-1)$, then $\rho>1$ and $\delta=0$, and $\jb{t}^{1-\rho}\log(2+t)$ is bounded because the negative power of $\jb{t}$ dominates the logarithmic factor. If $q=2\beta(p-1)$, then $\rho=1$ and $\delta=1$, so the last expression is equal to $C\|\psi\|_{Y(T)}$. Thus in any case, we get 
    \begin{align}\label{I_2}
    	(\log(2+t))^{-\delta} \jb{t}^{\gamma_q+1}II_1(t)
	\le C  \|\psi\|_{Y(T)}.
    \end{align}
   Combining \eqref{I_1} and \eqref{I_2}, we get  \eqref{claim-key1} and this completes the proof of the required lemma. 
\end{proof}
 The following result  is proved in \cite[Lemma 5.3]{ITW-2021} for $F(u)=|u|^p.$ For the proof, here we only use the bound $|F(u)|\lesssim|u|^p$.
\begin{lem} \label{lem:keyest2}
	For $u\in Z(T)$ we have
	\[
	\big\| F(u) \big\|_{Y(T)}
	\lesssim \|u\|_{X(T)}^p,
	\]
	where the implicit constant is independent of $T$.
\end{lem}

\begin{lem}\label{lem:linearX}
	Let $(u_0, u_1) \in (H^1(A) \cap L^q(X) )\times (L^2(X)\cap L^q(X))$ and define $u_A(t)=\D_0(t,A)u_0+\D_1(t,A)u_1$. Then $\|u_A\|_{X(T)}\lesssim I_0(u_0,u_1)$ uniformly in $T>0$, where 
    $$I_0 = I_0(u_0, u_1) :=\|u_0\|_{L^q} + \|u_0\|_{H^1(A)} + \|u_1\|_{L^q} + \|u_1\|_{L^2}.$$
\end{lem}

\begin{proof}
For a fixed $t\in(0,T)$, applying \eqref{lin-decay} with $(k,s)=(0,0)$, we obtain
	\begin{align}\label{L1}\nonumber
	\|u_A(t)\|_{L^2}&\le C\jb{t}^{-\gamma_q}\big(\|u_0\|_{L^q}+\|u_1\|_{L^q}\big)+Ce^{-t}\big(\|u_0\|_{L^2}+\|u_1\|_{H^{-2}(A)}\big)\\\nonumber
    &\leq C\jb{t}^{-\gamma_q}\big(\|u_0\|_{L^q}+\|u_1\|_{L^q}\big)+C\jb{t}^{-\gamma_q} \big(\|u_0\|_{H^1}+\|u_1\|_{L^2}\big)\\
    &= C\jb{t}^{-\gamma_q}I_0.
\end{align}
	 Similarly, applying \eqref{lin-decay} with $(k,s)=(0,1)$, we get 
\begin{align}\label{L2}\nonumber
	\|A^{\frac12}u_A(t)\|_{L^2}&\le C\jb{t}^{-\gamma_q-\frac12}(\|u_0\|_{L^q}+\|u_1\|_{L^q})+Ce^{-t}(\|u_0\|_{H^1(A)}+\|u_1\|_{H^{-1}(A)})\\
	&\le C\jb{t}^{-\gamma_q-\frac12}I_0.
	\end{align}
	Finally, taking $(k,s)=(1,0)$ in \eqref{lin-decay}, we find
\begin{align}\label{L3}\nonumber
	     \|\partial_tu_A(t)\|_{L^2}&\le C\jb{t}^{-\gamma_q-1}(\|u_0\|_{L^q}+\|u_1\|_{L^q})+Ce^{-t}(\|u_0\|_{L^2}+\|u_1\|_{L^2})\\
         &\le C\jb{t}^{-\gamma_q-1}I_0.
	\end{align}
	Multiplying \eqref{L1}, \eqref{L2}, and \eqref{L3}    by the corresponding weights in \eqref{def:X}, we get 
    \begin{align*} 
 &\jb{t}^{\gamma_q}
	\|\phi(t)\|_{L^2}
	+ \jb{t}^{\gamma_q + \frac12}
	\|A^\frac12 \phi(t)\|_{L^2}
	+  \jb{t}^{\gamma_q + 1}
	(\log(2+t))^{-\delta} \|\partial_t \phi(t)\|_{L^2}\\
    &\leq C(I_0+I_0+  
	(\log(2+t))^{-\delta}I_0)\leq CI_0,
    &\leq 
    \end{align*}
  where we used the fact that  $(\log(2+t))^{-\delta}\le(\log2)^{-1}$. Now taking  the supremum over $t\in(0,T)$, we conclude that
	$ \|u_A\|_{X(T)}\le CI_0,$ 
	where $C$ is independent of $T$.
\end{proof}

Using the tools developed above, we are now ready to prove Theorem \ref{thm:sdge}.
\begin{proof}[Proof of Theorem \ref{thm:sdge}]
	Let $(u_0, u_1) \in (H^1(A) \cap L^q(X) )\times (L^2(X)\cap L^q(X))$, and let $u\in Z(T)$ be the mild solution for every $T<T_{\max}$  obtained in Proposition \ref{prop:local}.   By \eqref{mild}, we can write  the solution $u=u_A+N[F(u)]$, where
	\[
	N[\psi](t):=\int_0^t\D_1(t-\tau,A)\psi(\tau)\,d\tau.
	\]
For a fix $T\in(0,T_{\max})$, as shown in the proof of Proposition \ref{prop:local}, $F(u)\in C([0,T];L^2(X))$. Moreover, Lemma \ref{lem:keyest2} gives $\|F(u)\|_{Y(T)}<\infty$, since $\|u\|_{X(T)}<\infty$ for $u\in Z(T)$. Therefore, Lemmas \ref{lem:linearX}, \ref{lem:keyest1}, and \ref{lem:keyest2} yield constants $C_1\ge 3$ and $C_2>0$, independent of $T$ and of the initial data, such that
	\begin{equation}\label{apriori}
		\begin{split}
		M(T)&:=\|u\|_{X(T)}
		\le  \| u_A \|_{X(T)} + \|N[F(u)]\|_{X(T)}\\
		&\le C_1 I_0 + C\|F(u)\|_{Y(T)}\\&\le
		C_1 I_0 + C_2 M(T)^p.
		\end{split}
	\end{equation}
We now show that $M$ is continuous and non-decreasing on $(0,T_{\max})$. Indeed,  since $u\in C([0,T];H^1(A))\cap C^1([0,T];L^2(X))$ for every $T<T_{\max}$, the function
	\[	g(t):=\jb{t}^{\gamma_q}\|u(t)\|_{L^2}+\jb{t}^{\gamma_q+\frac12}\|A^{\frac12}u(t)\|_{L^2}+\jb{t}^{\gamma_q+1}(\log(2+t))^{-\delta}\|\partial_tu(t)\|_{L^2}
	\]
	is continuous on $[0,T_{\max})$. As $M(T)=\sup_{0<t<T}g(t)$, it follows that $M$ is continuous and non-decreasing on $[0,T_{\max})$. Moreover, 
	\[
	\begin{split}
	\lim_{T\to0}M(T)=g(0)&=\|u_0\|_{L^2}+\|A^{\frac12}u_0\|_{L^2}+(\log2)^{-\delta}\|u_1\|_{L^2}\\
	&\le\sqrt2\|u_0\|_{H^1(A)}+\frac{1}{\log2}\|u_1\|_{L^2}\le  C_1 I_0
	\end{split}
	\]
	whenever $I_0>0$. If $I_0=0$, then $u\equiv0$ by uniqueness, and in this case there is nothing to prove. 
    
    Now choose $\ep_0>0$ sufficiently small so that $C_2(2C_1\ep_0)^{p-1}<\frac12$, and assume that $0<I_0.$ We claim that $M(T)<2C_1I_0$ for every $T\in(0,T_{\max})$. Suppose, to the contrary, that this is not the case. Since $M$ is continuous and $M(T)<2C_1 I_0$ for sufficiently small $T$, there exists $T_*\in(0,T_{\max})$ such that $M(T_*)=2C_1 I_0$. Applying \eqref{apriori} at $T=T_*$, we obtain
	\[
	2C_1I_0=M(T_*)\le C_1I_0+C_2(2C_1I_0)^{p-1}\,2C_1I_0< C_1I_0+\tfrac12\cdot2C_1I_0=2C_1I_0,
	\]
	which is a contradiction. Hence,
	\begin{equation}\label{est}
		\|u\|_{X(T)} \le 2C_1I_0\quad \text{for all } T\in(0,T_{\max}).
	\end{equation}
 Now suppose   that $T_{\max}<\infty$. By \eqref{est} and the definition \eqref{def:X}, for $0\le t<T_{\max}$ we have
	\[
	\|u(t)\|_{H^1(A)}+\|\partial_tu(t)\|_{L^2}\le\|u(t)\|_{L^2}+\|A^{\frac12}u(t)\|_{L^2}+\|\partial_tu(t)\|_{L^2}\le 2C_1I_0\big(2+\log(2+T_{\max})\big).
	\]
	Thus, $\|u(t)\|_{H^1(A)}+\|\partial_tu(t)\|_{L^2}$ remains bounded as $t\to T_{\max}$, contradicting the blow-up alternative in Proposition \ref{prop:local}. Therefore, $T_{\max}=\infty$.	Finally, for each $t\ge0$, we may choose $T>t$ in \eqref{est}, which gives \eqref{global-est} with constant $2C_1$. The estimate \eqref{global-Lr} then follows from \eqref{est} and Lemma \ref{lem:interpolation}, whose implicit constant is independent of $T$.
\end{proof}
We next show that, as $t\to \infty$, the solution is asymptotically approximated by the solution of the corresponding linear or nonlinear heat equation.
\subsection{Proof of Theorem \ref{thm:diffusion}}
Let $u$ be the global solution obtained in Theorem \ref{thm:sdge}. Then by the inequality \eqref{est}, we have $\|u\|_{X(\infty)}\lesssim I_0$. Thus Lemma \ref{lem:keyest2} yields
\begin{equation}\label{F-decay}
	\|F(u(\tau))\|_{L^2}\lesssim\jb{\tau}^{-b_2}I_0,\qquad \|F(u(\tau))\|_{L^\kappa}\lesssim\jb{\tau}^{-b_\kappa}I_0,\qquad\tau\ge0,
\end{equation}
where   $b_2=2\beta ( \frac{1}{q} - \frac{1}{2p})p$ and $b_\kappa:=2\beta ( \frac{1}{q} - \frac{1}{\kappa p})p$, and  we also used  the fact that $I_0^p\le I_0$ (by choosing $\varepsilon_0=1$). 

\begin{proof}[Proof of Theorem \ref{thm:diffusion} (i)]
	From the  mild solution notation \eqref{mild} and the definition of $u_A$, we have
	\[
	\begin{split}
	&u(t)-e^{-tA}(u_0+u_1)-\int_0^te^{-(t-\tau)A}F(u(\tau))\,d\tau\\
	&
    =\big(u_A(t)-e^{-tA}(u_0+u_1)\big)+\int_0^t\big(\D_1(t-\tau,A)-e^{-(t-\tau)A}\big)F(u(\tau))\,d\tau.
	\end{split}
	\]
	Therefore, \begin{equation*}
			\Big\|u(t)-e^{-tA}(u_0+u_1)
			-\int_0^t e^{-(t-\tau)A}F(u(\tau))\,d\tau\Big\|_{L^2}
			\lesssim R_1(t)+R_2(t),
		\end{equation*} where
	$$
	R_1(t):=\|u_A(t)-e^{-tA}(u_0+u_1)\|_{L^2}$$ and 
    $$
	R_2(t):=\int_0^t\big\|(\D_1(t-\tau,A)-e^{-(t-\tau)A})F(u(\tau))\big\|_{L^2}d\tau.
	$$
	For $R_1$, applying \eqref{lin-diffusion} with $k=s=0$ and using the fact that exponential decay dominates polynomial decay, we get
	\begin{align}\label{R-1}\nonumber
	    R_1(t)&\le C\jb{t}^{-\gamma_q-1}\big(\|u_0\|_{L^q}+\|u_1\|_{L^q}\big)+Ce^{-t}\big(\|u_0\|_{L^2}+\|u_1\|_{L^2}\big)\\&\le C\jb{t}^{-\gamma_q-1}I_0.
	\end{align}
 To estimate $R_2(t)$, we use \eqref{diffusion} with $i=1$, $k=s=0$, and $q$ replaced by $r\in\{\kappa,2\}$. Thus, for $s\ge0$ and $f\in L^r(X)\cap L^2(X)$, we have
	\begin{equation}\label{diff-r}
	\|(\D_1(s,A)-e^{-s A})f\|_{L^2}\le C\jb{s}^{-\gamma_\kappa-1}\|f\|_{L^\kappa}+Ce^{-s}\|f\|_{L^2}.
	\end{equation}
	We now  split the integral defining $R_2(t)$ into the intervals $[0,\frac t2]$ and $[\frac t2,t]$. For the intervals $[0,\frac t2]$, notice that $t-\tau\ge\frac t2$ and thus  $\jb{t-\tau}\ge\frac12\jb{t}$ and $e^{-(t-\tau)}\le e^{-\frac t2}$. Now  using \eqref{diff-r} with $r=\kappa$ and  from \eqref{F-decay}, we obtain
    \begin{align}\nonumber
       & \int_0^{\frac{t}{2}}\big\|(\D_1(t-\tau,A)-e^{-(t-\tau)A})F(u(\tau))\big\|_{L^2}d\tau\\\nonumber
       &\leq C \int_0^{\frac{t}{2}} \left( \jb{(t-\tau)}^{-\gamma_r-1}\|F(u(\tau)\|_{L^r}+Ce^{-(t-\tau)}\|F(u(\tau)\|_{L^2}\right) d\tau\\\nonumber
     &\leq C \int_0^{\frac{t}{2}} \left(\jb{t}^{-\gamma_r-1}\|F(u(\tau)\|_{L^r}+Ce^{-\frac{t}{2}}\|F(u(\tau)\|_{L^2}\right)d\tau\\
       &\leq \jb{t}^{-\gamma_\kappa-1} I_0 \int_0^{\frac{t}{2}}  \jb{\tau}^{-b_\kappa} d\tau  
	+Ce^{-\frac t2} I_0 \int_0^{\frac{t}{2}}  \jb{\tau}^{-b_2} d\tau  
    \end{align}
On the other hand, for  $[\frac t2,t]$, we apply \eqref{diff-r} with $r=2$, so that $\gamma_2=0$. Using $e^{-(t-\tau)}\le C\jb{(t-\tau)}^{-1}$ and $\jb{\tau}\ge\frac12\jb{t}$, we obtain the bound
	\begin{align}
       & \int_{\frac{t}{2}}^t\big\|(\D_1(t-\tau,A)-e^{-(t-\tau)A})F(u(\tau))\big\|_{L^2}d\tau\leq    C  \jb{t}^{-b_2}I_0 \int_{\frac{t}{2}}^t \jb{t-\tau}^{-1}  d\tau
    \end{align}
 Now  multiplying by $\jb{t}^{\gamma_q}$, we get that
	\[
	\begin{split}
		\jb{t}^{\gamma_q}R_2(t)
		&\le C\jb{t}^{-1-d} I_0\int_0^{\frac t2}\jb{\tau}^{-b_\kappa}d\tau
		+Ce^{-\frac t2}\jb{t}^{\gamma_q}I_0\int_0^{\frac t2}\jb{\tau}^{-b_2}\,d\tau +C\jb{t}^{\gamma_q-b_2}I_0\int_0^{\frac t2}\jb{\sigma}^{-1}\,d\sigma,
	\end{split}
	\]
	where  $d:=\gamma_\kappa-\gamma_q$ and the function $ 
	J(t)=\displaystyle  \jb{t}^{-d}\int_0^{\frac t2}\jb{\tau}^{-b_\kappa}d\tau$, defined in \eqref{J},  is bounded; see in the proof of Lemma \ref{lem:keyest1}.  On the other hand, since $b_2\ge0$, the integral in the second term is bounded by $\frac t2$. Finally, by \eqref{elem-int} and the identity $\gamma_q-b_2=-\rho$, the third term is bounded by $ 
	C\jb{t}^{-\rho}\log(2+t)\,I_0.$  Thus 
\[
	\begin{split}
		\jb{t}^{\gamma_q}R_2(t)
		&\le C\jb{t}^{-1-d} I_0 
		+Ce^{-\frac t2}\jb{t}^{\gamma_q+1}I_0 
	+C\jb{t}^{-\rho}\log(2+t)\,I_0.
	\end{split}
	\]
 Since $\rho\ge1$, with $\rho=1$ only when $\delta=1$, we have $ 
	\jb{t}^{-\rho}\log(2+t)
	\le C\jb{t}^{-1}(\log(2+t))^\delta$ and  
	consequently,
		\begin{align}\label{R-2}
        \jb{t}^{\gamma_q}R_2(t)
	\le C\jb{t}^{-1}(\log(2+t))^\delta I_0.
\end{align}
	Thus combining \eqref{R-1} and \eqref{R-2}, we get 
    \begin{equation*}
			\Big\|u(t)-e^{-tA}(u_0+u_1)
			-\int_0^t e^{-(t-\tau)A}F(u(\tau))\,d\tau\Big\|_{L^2}
			\lesssim
			\jb{t}^{-\gamma_q-1}(\log(2+t))^{\delta}I_0,
		\end{equation*}
\end{proof}

\begin{proof}[Proof of Theorem \ref{thm:diffusion} (ii)] Since $ b_\kappa=\rho-d$, the condition \eqref{profile-cond} is equivalent to $b_\kappa=\rho-d>1$. Since $d\ge0$, it follows that $\rho>1$, and hence $\eta=\min\{1,\rho-1\}>0$ and $\delta=0$. Moreover, $b_2=\gamma_q+\rho>1$. Therefore, \eqref{F-decay} yields
	\[
	\begin{gathered}
	\int_0^\infty\|F(u(\tau))\|_{L^\kappa}\,d\tau\le CI_0\int_0^\infty\jb{\tau}^{-b_\kappa}d\tau<\infty,\\
	\int_0^\infty\|F(u(\tau))\|_{L^2}\,d\tau\le CI_0\int_0^\infty\jb{\tau}^{-b_2}d\tau<\infty.
	\end{gathered}
	\]
	Thus the integral
		\(
		\int_0^\infty F(u(\tau))\,d\tau
		\)
		converges in $L^\kappa(X)\cap L^2(X)$.  Since $u_0+u_1\in L^2(X)$, we conclude that $M\in L^2(X)$ and $\|M\|_{L^2}\le CI_0$.	For  fix $(k,s)\in\{(0,0),(0,1),(1,0)\}$, we set $\ell:=k+\frac s2\le1$. For the case $1\le t\le2$, by \eqref{global-est}, we get 
	\[
	\|\partial_t^kA^{\frac s2}u(t)\|_{L^2}\le CI_0.
	\]
	On the other hand, the spectral theorem gives
	\[
	\|\partial_t^kA^{\frac s2}e^{-tA}M\|_{L^2}
	=\|A^\ell e^{-tA}M\|_{L^2}
	\le\sup_{\lambda\ge0}\lambda^\ell e^{-\lambda}\|M\|_{L^2}
	\le CI_0.
	\]
	Since   $ 
\inf_{1\le t\le 2}
\langle t\rangle^{-\gamma_q-\ell-\eta}
\log(2+t)>0,
$  
\[
\|\partial_t^k A^{\frac{s}{2}}
(u(t)-e^{-tA}M)\|_{L^2}
\lesssim CI_0\lesssim
\langle t\rangle^{-\gamma_q-\ell-\eta}
\log(2+t)I_0
\]
and hence \eqref{nl-profile} holds  for $1\le t\le2$.  We now assume that $t\ge2$. As $\D_1(0,\lambda)=0$, from the proof of Proposition \ref{prop:local}, we can write
	\[
	\partial_t\int_0^t\D_1(t-\tau,A)F(u(\tau))\,d\tau
	=\int_0^t\partial_t\D_1(t-\tau,A)F(u(\tau))\,d\tau.
	\]
	We  denote  \begin{align*}
	     m(\sigma):=\partial_\sigma^k\D_1(\sigma,A),\quad   h(\sigma):=(-A)^ke^{-\sigma A}=\partial_\sigma^ke^{-\sigma A}, \quad 
         F(\tau):=F(u(\tau))
	\end{align*} 
	 Then, from the mild solution definition given in \eqref{mild} and the definition of $M$, we have
	\begin{align}\label{EQ1}\nonumber
	\partial_t^kA^{\frac s2}\big(u(t)-e^{-tA}M\big)={}&\partial_t^kA^{\frac s2}\big(u_A(t)-e^{-tA}(u_0+u_1)\big)\\\nonumber
	&+A^{\frac s2}\Big(\int_0^tm(t-\tau)F(\tau)\,d\tau-h(t)\int_0^\infty F(\tau)\,d\tau\Big)\\
    &=\partial_t^kA^{\frac s2}\big(u_A(t)-e^{-tA}(u_0+u_1)\big)+T_1+T_2+T_3-T_4,
	\end{align}
    where
	\begin{align*}
	&T_1:=\int_0^{\frac t2}A^{\frac s2}\big(m(t-\tau)-h(t-\tau)\big)F(\tau)\,d\tau,\\
    &
		T_2:=\int_0^{\frac t2}A^{\frac s2}\big(h(t-\tau)-h(t)\big)F(\tau)\,d\tau,\\
		&T_3:=\int_{\frac t2}^tA^{\frac s2}m(t-\tau)F(\tau)\,d\tau-A^{\frac s2}h(t)\int_{\frac t2}^tF(\tau)\,d\tau,\\
		&T_4:=A^{\frac s2}h(t)\int_t^\infty F(\tau)\,d\tau.
\end{align*}	
	 Now we estimate each of the terms of \eqref{EQ1} separately. For the linear part, Lemma \ref{lem:diffusion-away}, applied with $r=q$, $f=u_0$, and $g=u_1$, gives
	
	\begin{align*}
&	\big\|\partial_t^kA^{\frac s2}\big(u_A(t)-e^{-tA}(u_0+u_1)\big)\big\|_{L^2}\\
	&\le C\jb{t}^{-\gamma_q-\ell-1}\big(\|u_0\|_{L^q}+\|u_1\|_{L^q}\big)
	+Ce^{-t}\big(\|u_0\|_{H^1(A)}+\|u_1\|_{L^2}\big)\\
	&\le C\jb{t}^{-\gamma_q-\ell-1}I_0,
	\end{align*}
	where $\ell:=k+\frac s2\le1.$ To estimate  $T_1$, for $0\le\tau\le\frac t2$, we use $t-\tau\ge\frac t2\ge1$. Thus, from Lemma \ref{lem:diffusion-away} applied with $r=\kappa, g=F(\tau)$, and \eqref{F-decay}, we get
	\[
	\|A^{\frac s2}(m(t-\tau)-h(t-\tau))F(\tau)\|_{L^2}
	\le C\jb{t}^{-\gamma_\kappa-\ell-1}\jb{\tau}^{-b_\kappa}I_0
	+Ce^{-\frac t2}\jb{\tau}^{-b_2}I_0.
	\]
	Thus, using the fact that $ \gamma_\kappa=\gamma_q+d$  and the boundedness of $\displaystyle  \jb{t}^{-d}\int_0^{\frac t2}\jb{\tau}^{-b_\kappa}d\tau$ (defined in \eqref{J}),  we have 
	\[
	\|T_1\|_{L^2} 
	\le C\jb{t}^{-\gamma_q-\ell-1}I_0,
	\] 
 To estimate $T_2$,  by the functional calculus, we can write  
	\[
	h(t-\tau)-h(t)=(-1)^k\big(e^{-(t-\tau)A}-e^{-tA}\big)A^k
	=(-1)^k\int_{t-\tau}^tA^{k+1}e^{-\sigma A}\,d\sigma.
	\]
	For $\sigma\ge t-\tau\ge\frac t2$, Lemma \ref{lem:LpLq} (with $q_1=\kappa$, $q_2=2$,  $\gamma=\ell+1$), together with the identity
$\gamma_\kappa=\gamma_q+d$, yields
	\[
	\|A^{\ell+1}e^{-\sigma A}\|_{L^\kappa\to L^2}
	\le C\sigma^{-\gamma_\kappa-\ell-1}
	\le Ct^{-\gamma_q-d-\ell-1}.
	\]
	Thus it follows from \eqref{elem-int} with $a=b_\kappa-1$ and \eqref{F-decay}  that
	\begin{align*}
	    \|T_2\|_{L^2}
	&\le Ct^{-\gamma_q-d-\ell-1}\int_0^{\frac t2}\tau \jb{\tau}^{-b_\kappa}\,d\tau\,I_0\\
    &\le C t^{-\gamma_q-d-\ell-1}
\int_0^{\frac t2}
\jb{\tau}^{-(b_\kappa-1)}\,d\tau\,I_0\\
    &	\le Ct^{-\gamma_q-d-\ell-1}I_0	\begin{cases}
		 1 & (b_\kappa>2),\\
		\log(2+t) & (b_\kappa=2),\\
		\jb{t}^{2-b_\kappa}  & (b_\kappa<2),
	\end{cases} 
	\end{align*}
Since $b_\kappa=\rho-d$ and $\eta=\min\{1,\rho-1\}$,  for $b_\kappa<2$ we obtain \[-d-1+2-b_\kappa=1-d-(\rho-d)=1-\rho\le-\eta.\]
 On the other hand, for $b_\kappa>2$ and
$b_\kappa=2$, since $d\ge0$ and $0<\eta\le1$, we have
\[
-d-1\le-1\le-\eta.
\]
 Therefore, combining the above estimates, we obtain
\begin{align*}
\|T_2\|_{L^2}
&\le CI_0
\begin{cases}
\jb{t}^{-\gamma_q-\ell-\eta}
& (b_\kappa>2),\\
\jb{t}^{-\gamma_q-\ell-\eta}\log(2+t)
& (b_\kappa=2),\\
\jb{t}^{-\gamma_q-\ell-\eta}
& (b_\kappa<2)
\end{cases}\\
&\le C\jb{t}^{-\gamma_q-\ell-\eta}
\log(2+t)\,I_0.
\end{align*}
where we used $\log(2+t)\ge1$ for $t\ge2$.   For $T_3$, the second estimate in \eqref{K1-L2}, we get it
	\[
	\|A^{\frac s2}m(\sigma)\|_{L^2\to L^2}
	\le C\jb{\sigma}^{-\ell}.
	\]
	On the other hand the spectral theorem gives
	\[
	\|A^{\frac s2}h(t)\|_{L^2\to L^2}
	=\sup_{\lambda\ge0}\lambda^\ell e^{-t\lambda}
	\le Ct^{-\ell}.
	\]
	Therefore using \eqref{F-decay} and $\jb{\tau}\ge\frac12\jb{t}$ for $\tau\ge\frac t2$, we obtain
	\[
	\begin{split}
	\|T_3\|_{L^2}
	&\le C\int_{\frac t2}^t\jb{t-\tau}^{-\ell}\|F(\tau)\|_{L^2}\,d\tau
	+Ct^{-\ell}\int_{\frac t2}^t\|F(\tau)\|_{L^2}\,d\tau\\
	&\le C\jb{t}^{-b_2}\Big(\int_0^{\frac t2}\jb{\sigma}^{-\ell}\,d\sigma
	+t^{1-\ell}\Big)I_0\\
	&\le C\jb{t}^{1-\ell-b_2}\log(2+t)\,I_0\\
	&=C\jb{t}^{-\gamma_q-\ell-(\rho-1)}\log(2+t)\,I_0,
	\end{split}
	\]
	where we have used \eqref{elem-int} and $b_2=\gamma_q+\rho$. Finally, for $T_4$, Lemma \ref{lem:LpLq} applied with $q_1=\kappa$, $q_2=2$, and $\gamma=\ell$, gives
	\[
	\|A^{\frac s2}h(t)f\|_{L^2}
	=\|A^\ell e^{-tA}f\|_{L^2}
	\le Ct^{-\gamma_\kappa-\ell}\|f\|_{L^\kappa}
	\]
	for $f\in L^\kappa(X)\cap L^2(X)$. Therefore,
	by \eqref{F-decay} and $b_\kappa>1$, we get 
	\[
	\left\|\int_t^\infty F(\tau)\,d\tau\right\|_{L^\kappa}
	\le\int_t^\infty\|F(\tau)\|_{L^\kappa}\,d\tau
	\le CI_0\int_t^\infty\jb{\tau}^{-b_\kappa}\,d\tau
	\le CI_0\jb{t}^{1-b_\kappa}.
	\]
	Thus for $d+b_\kappa=\rho$, we have
	\[
	\|T_4\|_{L^2}
	\le C\jb{t}^{-\gamma_q-d-\ell+1-b_\kappa}I_0
	=C\jb{t}^{-\gamma_q-\ell-(\rho-1)}I_0.
	\]
 Combining the estimates for the linear part and for $T_1,\dots, T_4$ in \eqref{EQ1}, we obtain \eqref{nl-profile} for $t\ge2$, which completes the proof of the theorem.

\end{proof}

\section{Examples}\label{sec:examples}
In this section, we present several examples of operators to which Theorems \ref{thm:linear} and \ref{thm:sdge} apply. For each example, we identify the exponent $\beta$ appearing in the heat semigroup estimate \eqref{ass:A}.
When $\beta>\frac12$, Assumption \ref{assum:B} is also
satisfied; see \cite[Section 6]{ITW-2021}, \cite{IT-2019} and their
references therein. For the nonlinear problem, we
additionally require that the conditions
\eqref{supercritical} and \eqref{additional-assum}
be satisfied. We begin this section with a simple sufficient condition for Assumption \ref{assum:B}.
\begin{rem}\label{rem:markov}
	Suppose that Assumption \ref{assum:A} holds for some $\beta>\frac12$ and that $e^{-tA}$ is sub-Markovian, meaning that $e^{-tA}$ is positivity preserving and
	\[
	\|e^{-tA}f\|_{L^\infty}\le\|f\|_{L^\infty}
	\]
	for $f\in L^2\cap L^\infty$. By self-adjointness and duality, $e^{-tA}$ is also contractive on $L^1$, and hence on every $L^r$, $1\le r\le\infty$. Moreover, Lemma \ref{lem:LpLq} gives
	\[
	\|e^{-tA}\|_{L^1\to L^\infty}
	\le\|e^{-\frac t2A}\|_{L^1\to L^2}
	\|e^{-\frac t2A}\|_{L^2\to L^\infty}
	\lesssim t^{-2\beta}.
	\]
	Interpolating this estimate with the $L^\infty$--$L^\infty$ bound, we obtain
	\[
	\|e^{-tA}\|_{L^r\to L^\infty}\lesssim t^{-\frac{2\beta}{r}},
	\]
	for $1\le r\le\infty$. Thus, Assumption \ref{assum:B} holds.
\end{rem}

\begin{example}[Laplacian on $\R^d$]\label{ex:Rd}
	Let $X=\R^d$ be equipped with the Lebesgue measure, and let $A=-\Delta$. In this case the heat kernel is given by $$ 
	(4\pi t)^{-\frac d2}e^{-\frac{|x-y|^2}{4t}},
	$$ 
	so that $\beta = \frac d4$. Moreover, the semigroup is sub-Markovian; see Remark \ref{rem:markov}. Theorem \ref{thm:sdge} therefore gives small-data global solutions to
	\[
	\partial_t^2u-\Delta u+\partial_tu-\Delta\partial_tu = |u|^{p-1}u
	\]
	for $p>1+\frac2d$ satisfying $\frac2p<\frac d2(p-1)$ and, when $d\ge3$, $p\le\frac d{d-2}$. The initial data belong to $(H^1\cap L^q)\times(L^2\cap L^q)$, where
	\[
	\max\left\{1,\frac2p\right\}\le q\le\min\left\{2,\frac d2(p-1)\right\}.
	\]
	The $L^2$ norm of the solution decays like $\jb{t}^{-\frac d2(\frac1q-\frac12)}$, which is the same decay rate as for the heat equation.
\end{example}

\begin{example}[Dirichlet Laplacian on an open set]\label{ex:Dirichlet}
	Let $\Omega\subset\R^d$, $d\ge1$, be an arbitrary open set, let $X=\Omega$ be equipped with the Lebesgue measure, and let $A=-\Delta_D$ be the Dirichlet Laplacian with domain
	\[
	\{f\in H^1_0(\Omega):\Delta f\in L^2(\Omega)\}.
	\]
	Its heat kernel satisfies the Gaussian upper bound
	\[
	0\le p_D(t,x,y)\le (4\pi t)^{-\frac d2}e^{-\frac{|x-y|^2}{4t}};
	\]
	see \cite{IMT-RMI,D_1989,Ouh_2005}. Hence $\beta=\frac d4$, and Assumption \ref{assum:B} holds for $d\ge3$. The conditions in Theorem \ref{thm:sdge} are the same as those in Example \ref{ex:Rd}; in particular, $p\le\frac{d}{d-2}$ when $d\ge3$.
\end{example}

\begin{example}[Sub-Laplacians and Rockland operators on graded Lie groups]
\label{ex:graded}
Let $X=\mathbb H^n$ be the $(2n+1)$-dimensional
Heisenberg group equipped with the Haar measure,
and let $A=\mathcal L$ be its positive sub-Laplacian.
Since the homogeneous dimension of $\mathbb H^n$
is $Q=2n+2$, Assumption \ref{assum:A} holds with
$\beta=\frac{n+1}{2}$. Moreover, the heat semigroup
is sub-Markovian; see Remark \ref{rem:markov}. 

More generally, if $\mathbb G$ is a stratified Lie
group of homogeneous dimension $Q$ and $A=\mathcal L$
is its positive sub-Laplacian, then the associated
heat kernel satisfies
\[
p_t(x,y)\lesssim t^{-\frac Q2}
\exp\Big(-\frac{d_{CC}(x,y)^2}{Ct}\Big),
\]
where $d_{CC}$ denotes the Carnot--Carath\'eodory
distance; see \cite{VSCC-1992}.
Thus, $\beta=\frac Q4$.

This framework extends further to positive Rockland
operators $\mathcal R$ of homogeneous degree $\nu>0$
on graded Lie groups of homogeneous dimension $Q$.
Indeed, the associated heat kernel satisfies
\[
\|p_t\|_{L^2(\mathbb G)}
\lesssim t^{-\frac Q{2\nu}};
\]
see \cite[Section 3]{BDN-2020}.
Consequently, Assumption \ref{assum:A} holds with
$ 
\beta=\frac Q{2\nu}.
$ 
Provided that Assumption \ref{assum:B} is satisfied
whenever required, \eqref{additional-assum} becomes
$p\le\frac Q{Q-\nu}$ when $Q>\nu$, while the
Fujita-type condition becomes
$p\ge1+\frac{\nu q}{Q}$.
In particular, taking $\nu=2$ recovers the
corresponding conditions for sub-Laplacians on
stratified Lie groups.
\end{example}

\begin{example}[Laplace--Beltrami operators]\label{ex:manifold}
Let $(M,g)$ be a complete $d$-dimensional Riemannian
manifold equipped with the Riemannian volume measure,
and let $A=-\Delta_g$. Assume that the associated heat
kernel satisfies the global Gaussian upper bound
\[
p_t(x,y)\lesssim t^{-\frac d2}
\exp\Big(-\frac{d_g(x,y)^2}{Ct}\Big),
\]
where $d_g$ denotes the geodesic distance on $M$.
Then Assumption \ref{assum:A} holds with
$\beta=\frac d4$. Moreover, the heat semigroup is
sub-Markovian; see Remark \ref{rem:markov}.
In this setting, \eqref{additional-assum} becomes
$p\le\frac d{d-2}$ when $d>2$, while the Fujita-type
condition becomes $p\ge1+\frac{2q}{d}$.
\end{example}

\begin{example}[Robin Laplacian on an exterior domain]\label{ex:Robin}
	Let $\Omega\subset\R^d$ be the exterior of a compact connected set with Lipschitz boundary, and let $\sigma\in L^\infty(\partial\Omega)$ satisfy $\sigma\ge0$. Let $A=-\Delta_\sigma$ be the self-adjoint operator associated with the form
	\[
	\int_\Omega\nabla f\cdot\overline{\nabla g}\,dx
	+\int_{\partial\Omega}\sigma f\,\overline g\,dS,
	\]
	where the choice $\sigma=0$ corresponds to the Neumann Laplacian $-\Delta_N$. For $d\ge3$, the corresponding heat kernels satisfy $p_D\le p_\sigma\le p_N$, and
	\[
	p_N(t,x,y)\lesssim t^{-\frac d2}e^{-\frac{|x-y|^2}{Ct}};
	\]
	see \cite{CWZ-1994,KM-2018,Ouh_2005}. The same Gaussian bound holds for $d=2$ if $\partial\Omega$ is of class $C^2$ and $\operatorname{ess\,inf}\sigma>0$, and for $d=1$ when $\Omega=(0,\infty)$ and $\sigma\ge0$ is constant; see \cite{KM-2018}. In all these cases, $\beta=\frac d4$.
\end{example}

\begin{example}[Schr\"odinger operators with Kato-type potentials]\label{ex:Schrodinger}
	Let $\Omega\subset\R^d$, $d\ge1$, be open, and let $A=-\Delta+V$ on $L^2(\Omega)$ with the Dirichlet boundary condition, where $V=V_+-V_-$, $V_\pm\ge0$, $V_+\in L^1_{\rm loc}(\Omega)$, and $V_-$ belongs to the Kato class $K_d(\Omega)$; see \cite{Simon-1982}. Assume in addition that
	\[
	\sup_{x\in\Omega}\int_\Omega\frac{V_-(y)}{|x-y|^{d-2}}\,dy<\frac{\pi^{\frac d2}}{\Gamma(\frac d2-1)}
	\quad\text{if } d\ge3,\qquad
	V_-=0\quad\text{if } d=1,2.
	\]
	Then the heat kernel of $A$ satisfies a Gaussian upper bound \cite{IMT-RMI,Simon-1982}, and hence $\beta=\frac d4$. The critical inverse-square potential $V_-=c|x|^{-2}$ is not covered by this condition. If $V\ge0$, then the corresponding semigroup is also dominated by the free heat semigroup.
\end{example}

\begin{example}[Repulsive delta potential]\label{ex:delta}
	Let $X=\R$ be equipped with the Lebesgue measure, and let
	\[
	A=-\frac12\partial_x^2+\gamma\,\delta(x),
	\qquad \gamma>0,
	\]
	be defined as a self-adjoint operator through its associated quadratic form \cite{AGHH_1988}. Then
	\[
	\|e^{-tA}\|_{L^{q_1}\to L^{q_2}}\lesssim t^{-\frac12(\frac1{q_1}-\frac1{q_2})},
	\qquad 1\le q_1\le q_2\le\infty;
	\]
	see \cite{AGHH_1988,HMZ-2007,Seg-2015}. Thus, $\beta=\frac14<\frac12$, so Assumption \ref{assum:B} is not needed. In this case, \eqref{supercritical} becomes $p>3$, while \eqref{additional-assum} imposes no restriction.
\end{example}

\begin{example}[Uniformly elliptic operators]\label{ex:elliptic}
	Let $\Omega\subset\R^d$, $d\ge1$, be open, and let $A$ be the operator associated with the form
	\[
	\mathfrak q(f,g)=\int_\Omega\Big\{\sum_{k,j=1}^d a_{kj}(x)\,\partial_kf\,\overline{\partial_jg}+a_0(x)f\,\overline g\Big\}\,dx,
	\qquad f,g\in H^1_0(\Omega),
	\]
	where $a_{kj}=a_{jk}$ and $a_0\ge0$ are real-valued $L^\infty$ functions, and
	\[
	\sum_{k,j}a_{kj}(x)\xi_k\xi_j\ge\eta|\xi|^2
	\]
	for some $\eta>0$. Then $A$ is non-negative and self-adjoint, and its heat kernel satisfies a Gaussian upper bound \cite[Theorem 6.8]{Ouh_2005}. Consequently, $\beta=\frac d4$, and the semigroup is sub-Markovian.
\end{example}

\begin{example}[Laplacian on the Sierpinski gasket]\label{ex:SG}
	Let $X\subset\R^d$, $d\ge2$, be the unbounded Sierpinski gasket, equipped with the induced metric $\rho$ and the Hausdorff measure $\mu$ of dimension $D_{SG}=\log_2(d+1)$. Let $A$ be the generator of the standard local Dirichlet form on $X$. Its heat kernel satisfies the sub-Gaussian bound
	\[
	p_{SG}(t,x,y)\lesssim t^{-\frac{D_{SG}}{m}}
	\exp\Big(-\frac{\rho(x,y)^{\frac{m}{m-1}}}{Ct^{\frac1{m-1}}}\Big),
	\qquad m=\log_2(d+3);
	\]
	see \cite{Bar_1995,BDN-2020}. Hence $\beta=\frac{D_{SG}}{2m}<\frac12$. Therefore, Assumption \ref{assum:B} is not needed, and \eqref{additional-assum} imposes no restriction. This provides an example of a genuine metric measure space that is not a Euclidean domain.
\end{example}

\begin{example}[Fractional powers]\label{ex:fractional}
	Let $X=\Omega\subset\R^d$ be open and equipped with the Lebesgue measure, and let $L$ be a non-negative self-adjoint operator on $L^2(\Omega)$ whose heat kernel satisfies
	\[
	|p_L(t,x,y)|\lesssim t^{-\frac dm}
	\exp\Big(-\frac{|x-y|^{\frac m{m-1}}}{Ct^{\frac1{m-1}}}\Big)
	\]
	for some $m>1$. For example, $m=2$ in Examples \ref{ex:Rd}--\ref{ex:elliptic}. For $\nu>0$, let $A=L^{\frac\nu2}$. Then Assumptions \ref{assum:A} and \ref{assum:B} hold with
	\[
	\beta = \frac{d}{m\nu};
	\]
	see \cite{BDN-2020,Iwa-2018,BBD-2020,IMT-Besov,ITW-2021}. In particular, $A=(-\Delta)^{\frac\nu2}$ on $\R^d$ or $A=(-\Delta_D)^{\frac\nu2}$ on an open set $\Omega$ gives $\beta=\frac{d}{2\nu}$. In this setting, \eqref{additional-assum} becomes $p\le\frac{2d}{2d-m\nu}$ when $d>\frac{m\nu}2$, while the Fujita-type condition becomes $p\ge1+\frac{m\nu q}{2d}$.
\end{example}

\section*{Acknowledgments}
M.I. is supported by JSPS KAKENHI Grant Numbers
JP25K24910 and JP23K03174.
 SSM is supported by the DST-INSPIRE Faculty Fellowship, Registration no. IFA23-MA203.
\\

 \noindent \textbf{Conflict of interest statement:} On behalf of the authors, the corresponding author states that there is no conflict of interest.
\newline
\textbf{Data availability statement:} Data sharing does not apply to this article as no datasets were generated or analyzed during the current study.

\end{document}